\documentclass[11pt,a4paper]{article}
\usepackage[margin=27mm]{geometry}
\usepackage{amsmath,amssymb,amsthm,lmodern}
\usepackage[T1]{fontenc}
\usepackage{xcolor}
\usepackage[colorlinks=true]{hyperref}
\usepackage{array,longtable}
\allowdisplaybreaks[1]
\hypersetup{pdftitle={Residue Conformal Pairs for General Collar Metrics},
 pdfauthor={Yong Wang},pdfsubject={General collars, boundary residues and conformal operators},
 linkcolor=blue!45!black,citecolor=teal!70!black,urlcolor=blue!55!black}
\numberwithin{equation}{section}
\newtheorem{theorem}{Theorem}[section]
\newtheorem{lemma}[theorem]{Lemma}
\newtheorem{proposition}[theorem]{Proposition}
\newtheorem{corollary}[theorem]{Corollary}
\DeclareMathOperator{\tr}{tr}\DeclareMathOperator{\Ric}{Ric}
\DeclareMathOperator{\diver}{div}\DeclareMathOperator{\Wres}{Wres}

\newcommand{\dd}{\mathrm d}\newcommand{\Om}{\Omega}
\newcommand{\av}{\mathcal I}
\title{Residue Conformal Pairs for General Collar Metrics}
\author{Yong Wang\\[4pt]
\small School of Mathematics and Statistics, Northeast Normal University,\\
\small Changchun, Jilin 130024, China\\[2pt]
\small E-mail: \href{mailto:wangy581@nenu.edu.cn}{wangy581@nenu.edu.cn}}
\date{}
\begin{document}\maketitle
\begin{abstract}
We extend the construction in Wang's Theorem 2.1 to arbitrary smooth positive collar metrics, with a fixed collar convention for the auxiliary multiplier, and calculate the four-dimensional boundary density. In the explicitly stated unscaled convention, it is $8\pi^2\diver_\Sigma((\nu u)\nabla^\Sigma v+(\nu v)\nabla^\Sigma u)\dd V_\Sigma$. In particular, this resolves the vanishing conjecture in Remark 1 on page 49 of Wang's paper in Letters in Mathematical Physics 77 (2006): under the normal-independence assumption of that calculation, the boundary density vanishes. The result extends this vanishing to general smooth collar metrics and, more generally, to functions with zero normal derivative along the boundary. The proof removes the Hardy projection by parity, pairs the subprincipal contributions, and evaluates the remaining principal-symbol tensor integral. In every even dimension, the same argument gives a finite local tangential-divergence expression. We also evaluate two differently grouped triple-commutator boundary residues in dimension four: both vanish, with separately vanishing interior and boundary densities, as shown by an explicit symbol calculation and Hodge-star grading. For even dimensions at least six, we construct two ordered quartic conformal pairs. In dimension six, finite metric-jet formulas represent their common interior density and their distinct boundary densities, with covariable integration evaluated by explicit moments. We reduce several families of jets to geometric contractions. Flat examples yield nonzero interior and boundary coefficients. Finally, we distinguish the isolated residue density from the Chang--Qing and higher conformal boundary operators and their nonlocal Dirichlet-to-Neumann realizations. We specify the normalization and test-function hypotheses at each stage.
\end{abstract}


\clearpage
\begingroup
\fontsize{9.5}{10.65}\selectfont
\makeatletter
\renewcommand*{\l@subsection}{\@dottedtocline{2}{1.5em}{3.45em}}
\makeatother
\setlength{\parskip}{0pt}
\tableofcontents
\endgroup
\clearpage

\section{Introduction}
\subsection{Residues and conformal geometry}
Conformally covariant operators connect local differential geometry with global spectral invariants. Their coefficients record curvature, while their transformation laws make it possible to compare analytic quantities across a conformal class. The fourth-order operator of Paneitz \cite{Paneitz} and the conformally invariant powers of the Laplacian constructed by Graham, Jenne, Mason, and Sparling \cite{GJMS} are central examples. In even dimension $n$, the critical member has order $n$ and acts on functions of conformal weight zero. This critical case is particularly natural for integral constructions, because the transformation of the output is cancelled by that of the volume density. The restriction to the critical range on a general even-dimensional conformal manifold is substantive: the nonexistence theorem of Gover and Hirachi \cite{GH} rules out an unrestricted continuation of natural conformal powers beyond that range.

A different route to conformal geometry is provided by noncommutative integration. In Connes' quantized calculus, multiplication by a function is compared with an operator encoding the geometry, and the commutator plays the role of a differential \cite{Connes}. For the operator on middle-degree differential forms, conformal invariance is built into the underlying Hilbert-space structure. The Wodzicki residue then extracts a local differential expression from a product of commutators. This procedure connects the complete symbol of a pseudodifferential operator with a conformally invariant bilinear density. Its attraction is that the construction starts from an operator and determines the density, including its coefficients, rather than selecting an invariant expression on geometric grounds alone.

Ugalde developed this approach in arbitrary even dimension \cite{Ugalde}. Integration of the resulting bilinear density on a closed manifold defines a formally self-adjoint differential operator with critical conformal covariance and leading term proportional to the appropriate power of the Laplacian. In the conformally flat case, the normalized construction agrees with the critical GJMS operator. The distinction between this comparison and an identification on arbitrary curved conformal manifolds will be maintained here. It becomes especially important when asking whether a boundary density similarly defines a canonical higher-order boundary operator.

\subsection{What changes in the presence of a boundary}
A boundary introduces both geometric and analytic data. Geometrically, the induced metric is accompanied by the second fundamental form and by normal jets of the ambient metric and the test functions. Analytically, truncating a pseudodifferential operator to one side of a hypersurface does not commute with composition. The resulting singular Green contribution is an essential part of the boundary calculus of Boutet de Monvel \cite{BdM}. The residue trace of Fedosov, Golse, Leichtnam, and Schrohe \cite{FGLS} incorporates this contribution and is the appropriate replacement for the closed-manifold residue.

Wang used this trace to construct an interior--boundary pair of bilinear forms \cite{WangJGP,WangLMP}. The LMP paper treats collars of the form $\dd t^2+h(t)^{-1}\gamma$ and establishes the locality, extension independence, symmetry, and conformal invariance of the pair. Its four-dimensional discussion studies test functions independent of the normal coordinate and isolates the dependence of the boundary symbol calculation on the first normal metric derivative. This provides a natural starting point for the general-collar problem: which properties of the construction use only smoothness and conformal covariance, and which features of the calculation depend on the special metric ansatz?

The warped assumption suppresses the trace-free part of the second fundamental form. It is therefore tempting to expect that allowing an anisotropic tangential metric immediately produces a boundary term involving that tensor. Such an expectation is a useful guide to possible invariant expressions, but it does not determine the residue. Several conformal tensors can have the same weight, and some of their coefficients may vanish after summing all symbol contributions. Moreover, a local boundary density may be a tangential divergence. It can then be nonzero pointwise, detectable by a nonconstant multiplier, and yet have zero integral over a closed boundary. These distinctions are decisive for the question considered here.

\subsection{The general-collar problem and the principal result}
Let $M^n$ be a compact oriented smooth manifold with smooth boundary $\Sigma$, where $n=2m$ is even. Near the boundary allow
\begin{equation}\label{lapse}
 g=N(x',t)^2\dd t^2+\gamma_t,\qquad N>0.
\end{equation}
Here $N$ is an arbitrary positive lapse and $\gamma_t$ is a smooth family of tangential metrics. Test functions are denoted by $u,v$. We assume no warped-product, umbilicity, flatness, or normal-independence condition unless explicitly stated. The first objective is to extend the local construction of the conformal pair to this class of metrics with the multiplier/collar convention made explicit. The second is to evaluate the four-dimensional boundary density, retaining all first metric jets and all function jets allowed by the symbol order. The third is to determine what the resulting boundary pairing can, and cannot, define in the manner of Ugalde's interior construction.

The operator is the middle-form operator $F=(\dd\delta-\delta\dd)\Delta_H^{-1}$, interpreted modulo smoothing operators. Its truncation is denoted by $F_+$. We use left Kohn--Nirenberg symbols and $D_x=-i\partial_x$. The normal Hardy projection $\pi^+$ selects the part whose poles lie in the upper half-plane. The inward normal is $\nu$; in geodesic collar coordinates $s\ge0$, $\nu=\partial_s$ at the boundary.

\paragraph{Normalization.}
All residue formulas below are fixed by the explicit symbol integrals in Sections~2 and~3. We multiply both the interior and boundary symbol formulas by a common constant $\rho_n$. The \emph{unscaled convention} means $\rho_n=1$. If both formulas are instead multiplied by $(2\pi)^{-n}$, set $\rho_n=(2\pi)^{-n}$. This makes every numerical coefficient auditable, independently of normalizations used in different publications. In particular,
\begin{equation}\label{constant}
 c_4=8\pi^2\rho_4.
\end{equation}
Boundary densities are written using the positive measure. Replacing the inward normal by the outward normal in our final formula introduces a minus sign.

The four-dimensional result is
\begin{equation}\label{main}
 \boxed{\Om_3(u,v)=c_4\diver_\Sigma
 \big((\nu u)\nabla^\Sigma v+(\nu v)\nabla^\Sigma u\big)\dd V_\gamma.}
\end{equation}
Here $\nabla^\Sigma$ and $\diver_\Sigma$ use the induced metric. The local density can be nonzero, but its integral over the entire closed boundary is zero. If $\nu u=\nu v=0$ along $\Sigma$, the density itself vanishes.

This conclusion differs from simply inserting the independently conformally invariant expression $L^\circ(\nabla^\Sigma u,\nabla^\Sigma v)\dd V_\gamma$. That expression is a legitimate extrinsic invariant, but the present residue calculation does not produce it as an additional term. Its possible nonvanishing therefore does not establish nonvanishing of the residue density considered here. In the original warped setting with normal-independent functions, \eqref{main} proves the vanishing conjectured in \cite[p.~49, Remark~1]{WangLMP}; Corollary~\ref{cor:LMPconjecture} states this consequence with its hypotheses.

\subsection{The calculation and its operator-theoretic meaning}
The proof of \eqref{main} uses the structure of the complete symbol before expanding it into geometric tensors. The homogeneous commutator symbols have a definite parity under reversal of the full covariable. In even dimension this allows the integrated Hardy projection to be replaced by one half of the unprojected integral. Symmetry of the residue pairing then pairs the two normal-derivative contributions and the two subprincipal contributions. Their cancellation is exact and includes the metric derivatives carried by the subprincipal symbol. The remaining tangential contribution reduces to an orthogonally invariant tensor integral of derivatives of the principal symbol on middle forms. Evaluating this integral determines the constant in \eqref{main}. This organization makes it possible to audit the calculation without suppressing the terms most sensitive to the general metric.

The same parity and symmetry argument gives a finite expression for $\Om_{n-1}$ as a local tangential divergence in every even dimension, with the collar convention fixed. The resulting unweighted boundary pairing vanishes. Accordingly, a direct boundary repetition of Ugalde's prescription does not yield a nonzero operator from this isolated density. The conclusion concerns this particular residue pairing. It does not deny the existence of higher conformal boundary operators, whose construction uses additional interior equations and boundary data.

That separate theory begins in dimension four with the third-order conformally covariant operator appearing in Chang and Qing's work on determinants and trace inequalities \cite{CQ}. Branson and Gover developed conformal boundary problems and their associated nonlocal boundary operators \cite{BG}. Case gives an explicit Paneitz boundary system, together with its first- and third-order Dirichlet-to-Neumann realizations \cite{Case}. Gover and Peterson construct higher-order families, including critical operators on odd-dimensional boundaries \cite{GP}. These developments are related to the scattering construction of conformal operators by Graham and Zworski \cite{GZ}, but a comparison requires the relevant filling, normalization, and analytic hypotheses. A local operator acting on ambient function jets and a nonlocal operator acting on boundary values alone are different objects, even when they have the same formal order and conformal weight.

The relation to the preceding work is therefore precise. The construction extends the metric class in Wang's LMP framework, and the four-dimensional computation retains normal-dependent functions. The general-dimensional formula describes the residue density rather than proposing a new boundary-value system. The discussion of higher operators explains why a vanishing integrated residue density cannot by itself be identified with the Chang--Qing operator or a higher Dirichlet-to-Neumann operator. In particular, the normal-dependent flat calculation below makes a distinction between pointwise and integrated vanishing that must be retained when comparing earlier statements. The manuscript presents this comparison as an explicit calculation under specified conventions, without assuming an unproved identification of different constructions.

Theorem~\ref{thm:four} and Connes' closed four-dimensional formula
\cite{Connes} express a residue of commutators of the order-zero
pseudodifferential operator $F$ by a pair of geometric densities.
The Kastler--Kalau--Walze theorem \cite{Kastler,KalauWalze} and its
boundary treatment \cite{WangGravity} give a related passage from a
residue to geometry for powers of the Dirac operator and the
Einstein--Hilbert action. The comparison concerns this passage from
operators to geometry. The conformal pairing studied here has a
different defining operator and functional.

In dimension four \eqref{main} allows a direct comparison with products
and pairings of conformal boundary operators. In general even dimension
Theorem~\ref{thm:divergence} establishes a divergence identity, while
identification with any previously known local invariant would require
further comparison of the geometric coefficients. Realizing a density
as the particular residue \eqref{functional} and establishing novelty of
the geometric expression are separate questions.

\subsection{Organization of the paper}
Section~2 gives the general-metric construction and proves extension independence, uniqueness, symmetry, and conformal invariance. Section~3 records the finite boundary formula in arbitrary even dimension and the recursive determination of its symbols. Section~4 proves the parity reduction and the tangential-divergence identity. Section~5 evaluates all five four-dimensional symbol cases, derives the geometric formula, and states the resolution of the LMP vanishing conjecture. Section~6 rewrites the answer for the lapse metric, verifies its conformal law, and supplies local and integrated examples. Section~7 explains the obstruction to an unweighted boundary analogue of Ugalde's operator. Section~8 distinguishes this issue from the standard conformal boundary systems and their nonlocal realizations. Section~\ref{sec:triple} computes both triple-commutator truncation groupings, including their interior and boundary densities. Section~\ref{sec:quartic} constructs two quartic pairs in even dimensions at least six and gives their six-dimensional metric-jet formulas, including five boundary cases for each cut and nonzero flat examples. The final section summarizes the scope of the conclusions. The algebraic checks are carried out within the corresponding calculations.

\section{General-metric version of the LMP construction}
\subsection{Smooth extension and the operator}
Fix a collar identification. Extend the coefficients of $g$ smoothly across $\Sigma$ to a small two-sided collar. Positivity is an open condition and persists after reducing the collar width. Extend further to a smooth metric $\widetilde g$ on a closed double $\widetilde M$. Reflection is unnecessary and would generally fail to be smooth.

Let $G$ be the Green operator of the Hodge Laplacian $\Delta_H=\dd\delta+\delta\dd$ on $m$-forms, equal to zero on its finite-dimensional kernel. Set
\begin{equation}\label{F}
 F=(\dd\delta-\delta\dd)G.
\end{equation}
The Hodge decomposition gives $F=2\Pi_{\mathrm{ex}}-1$ modulo a harmonic projection, where $\Pi_{\mathrm{ex}}$ is the orthogonal projection onto exact middle forms. On middle forms, the $L^2$ inner product is unchanged by a conformal rescaling: the inverse metric contributes $e^{-2m\omega}$ and the volume contributes $e^{n\omega}$. The exact subspace is metric independent. Therefore
\begin{equation}\label{Fcov}
 F_{e^{2\omega}\widetilde g}=F_{\widetilde g}\pmod{\Psi^{-\infty}}.
\end{equation}
The complete symbol of $F$ is classical of order zero and has the transmission property. These follow from the differential-operator construction and the elliptic parametrix recursion. Smoothing terms do not enter any residue considered here.

\subsection{Definition and the generalized theorem}
Let $A_u=[F,u]$ and let $A_{u,+}=r^+A_ue^+$. Multiplication has no truncation defect, so $[F_+,u_+]=A_{u,+}$. For a multiplier $w$ independent of the chosen collar variable near the boundary, define
\begin{equation}\label{functional}
 \mathcal R_g(w;u,v)=\widetilde{\Wres}\big(w_+A_{u,+}A_{v,+}\big).
\end{equation}
Fix the interior density, rather than allowing it to change by a divergence, by
\begin{equation}\label{interior}
 \Om_n(u,v)=\rho_n\int_{|\xi|=1}
 \tr\sigma_{-n}(A_uA_v)(x,\xi)\,\sigma(\xi)\dd x.
\end{equation}
The boundary density is determined by
\begin{equation}\label{decompose}
 \mathcal R_g(w;u,v)=\int_M w\Om_n(u,v)
                   +\int_\Sigma w|_\Sigma\Om_{n-1}(u,v).
\end{equation}

The extension of the multiplier is part of this definition.
For instance, if $w(x',s)=\varphi(x')$ near $s=0$, all its positive
normal derivatives vanish there. Changing the collar while keeping
$\varphi$ fixed can change the higher normal derivatives of its
extension in the first chart. In dimension four the boundary order
condition permits at most one such derivative. The two choices of
extension then give the same boundary term whenever the collar
directions span the same normal line, since both differentials vanish
on that line and agree on $T\Sigma$. This permits the use of geodesic
coordinates for \eqref{lapse} in the four-dimensional calculation.

\begin{theorem}[General-collar extension of the LMP construction]\label{thm:extension}
For any smooth metric \eqref{lapse}, the construction \eqref{interior}--\eqref{decompose} defines a unique local bilinear pair, with the indicated multiplier/collar convention. It is independent of the extensions of the metric and functions to the double, symmetric in $u,v$, zero when either function is constant, and conformally invariant under $g\mapsto e^{2\omega}g$ for arbitrary smooth $\omega$, keeping the collar convention fixed. The interior density has differential weight $n$, and the boundary density has weight $n-1$.
\end{theorem}
\begin{proof}
We separate the points of the argument.

\emph{Existence.} Composition in the boundary pseudodifferential calculus splits $A_{u,+}A_{v,+}$ into the truncation of $A_uA_v$ and a singular Green contribution. The residue formula of \cite{FGLS}, in the convention fixed by Section~3, gives \eqref{decompose}. Since $w$ is constant in the collar direction, its multiplication factors out of the boundary normal trace as $w|_\Sigma$.

\emph{Locality and extension independence.} Only finitely many homogeneous symbols and their derivatives enter the interior term of degree $-n$ and the corresponding normal trace. Parametrix recursion expresses each of these in finite jets of the metric and test functions. Two smooth extensions agreeing on $M$ have identical one-sided jets at its boundary, hence identical relevant symbols. Their residue densities coincide.

\emph{Uniqueness.} The interior density is prescribed by \eqref{interior}. If two boundary densities satisfy \eqref{decompose}, their difference integrates to zero against every smooth boundary function: any such function extends to a collar-constant multiplier. Thus their difference vanishes pointwise. This argument would not justify uniqueness if the interior form were permitted to change by an exact form.

\emph{Conformal invariance.} Extend $\omega$ smoothly to the double and use $e^{2\widetilde\omega}\widetilde g$ as the extension of the rescaled metric. Equation~\eqref{Fcov} shows that the commutators, their truncations and the corresponding residues agree modulo smoothing terms. The interior density is invariant; uniqueness in \eqref{decompose} gives invariance of the boundary density. Extension independence removes the auxiliary choices made in this comparison.

\emph{Symmetry.} For any trace $\tau$, any operator $S$, and mutually commuting multipliers $w,u,v$, cyclic expansion of the four terms gives
\[
 \tau(w[S,u][S,v])=\tau(w[S,v][S,u]).
\]
Indeed, the terms with two separated copies of $S$ are exchanged by cyclicity, while the terms containing $uv$ or $S^2$ are already symmetric. Apply this to the boundary residue trace and separately to the closed-manifold residue defining \eqref{interior}. Equation~\eqref{decompose} and uniqueness give symmetry of the boundary density. No assertion that $F_+^2=1$ is needed.

\emph{Constants and order.} A commutator with a constant vanishes. The degree conditions in symbol composition give total differential weights $n$ and $n-1$, respectively; both functions are differentiated at least once. This proves the remaining claims.
\end{proof}

\section{The exact formula in every even dimension}
Write $p_{-j}=\sigma_{-j}(F)$ and $a_r(u)=\sigma_r([F,u])$. Then
\begin{equation}\label{commgeneral}
 a_{-q}(u)=\sum_{1\le|\beta|\le q}\frac{1}{\beta!}
 (\partial_\xi^\beta p_{-q+|\beta|})(D_x^\beta u),\qquad q\ge1.
\end{equation}
In a boundary chart, set $z=\xi_n$. The full boundary formula is
\begin{align}\label{alln}
 \Om_{n-1}(u,v)={}&\rho_n
 \sum_{\substack{r,l\le-1,\ j,k\ge0,\ \alpha\in\mathbb N^{n-1}\\
 r+l-j-k-|\alpha|-1=-n}}
 \frac{(-i)^{|\alpha|+j+k+1}}{\alpha!(j+k+1)!}\notag\\
 &\quad\times\int_{|\xi'|=1}\int_{\mathbb R}
 \tr\left[
 (\partial_s^j\partial_{\xi'}^\alpha\partial_z^k a_r(u)^+)
 (\partial_{x'}^\alpha\partial_z^{j+1}\partial_s^k a_l(v))
 \right]\dd z\,\sigma(\xi')\dd x'.
\end{align}
This is finite: $(-r)+(-l)+j+k+|\alpha|=n-1$. It is meaningful for every even $n$, not an infinite formal answer with unspecified summation constraints. In dimension two the index set is empty and the boundary density is zero.

\subsection{A recursive prescription for every coefficient}
Let $q_2,q_1,q_0$ be the symbols of $\Delta_H$, and $c_2,c_1,c_0$ those of $C=\dd\delta-\delta\dd$. If $b_{-2-h}$ are the symbols of $G$, then
\begin{align}
 b_{-2}&=q_2^{-1},\qquad q_2=|\xi|_g^2\mathrm{Id},\\
 b_{-2-h}&=-q_2^{-1}
 \sum_{\substack{0\le a\le2,\ b\ge0,\ \beta\ge0\\a+b+|\beta|=h\\(a,b,\beta)\ne(0,h,0)}}
 \frac{1}{\beta!}(\partial_\xi^\beta q_{2-a})D_x^\beta b_{-2-b},\quad h\ge1,\label{inverse}\\
 p_{-h}&=\sum_{\substack{0\le a\le2,\ b\ge0,\ \beta\ge0\\a+b+|\beta|=h}}
 \frac{1}{\beta!}(\partial_\xi^\beta c_{2-a})D_x^\beta b_{-2-b}.\label{psymbol}
\end{align}
Equations~\eqref{commgeneral}, \eqref{alln}, \eqref{inverse}, and \eqref{psymbol} provide an effective expression with all coefficients determined. A full expansion in curvature tensors in high dimension is much longer and is not supplied here.

In boundary normal geometry, the resulting coefficient can be organized into complete contractions of ambient curvature and its derivatives, the second fundamental form and its boundary/normal derivatives, and jets of $u,v$. A derivative has weight one, curvature weight two, and the second fundamental form weight one. Each contraction has total weight $n-1$, with at least one derivative on each function. Equivalently, in boundary jets $u_q=\partial_s^q u|_\Sigma$, its local form is
\begin{equation}\label{jetform}
 \frac{\Om_{n-1}(u,v)}{\dd V_\gamma}
 =\sum C^{IJ}_{pq}(g)\,(\nabla_\Sigma^I u_p)(\nabla_\Sigma^Jv_q),
\end{equation}
with $p+|I|\ge1$, $q+|J|\ge1$, and coefficient weight
$n-1-p-q-|I|-|J|\ge0$. Formula~\eqref{alln}, rather than a free choice of conformal tensors, determines these coefficients.

\section{Parity and the tangential-divergence reduction}

We first eliminate the normal Hardy projection from the integrated symbol
formula. We then use symmetry in the two functions to transfer derivatives
between the factors. The first operation uses reflection of the full
covariable. The second uses homogeneity and integration by parts. We keep
the collar and the convention for the multiplier fixed throughout.

\begin{lemma}[Symbol parity]\label{lem:parity}
For $h\geq 0$ one has $p_{-h}(x,-\xi)=(-1)^h p_{-h}(x,\xi)$.
For every $r\leq-1$ one has
\begin{equation}
 a_r(u)(x,-\xi)=(-1)^r a_r(u)(x,\xi).
\end{equation}
\end{lemma}
\begin{proof}
Suppose $H(x,-\xi)=\epsilon H(x,\xi)$ with $\epsilon\in\{1,-1\}$.
Differentiating this equality and using the chain rule gives
\[
 (\partial_\xi^\beta D_x^\lambda H)(x,-\xi)
 =\epsilon(-1)^{|\beta|}
   (\partial_\xi^\beta D_x^\lambda H)(x,\xi).
\]
Each homogeneous differential symbol $q_{2-a}$ or $c_{2-a}$ is a polynomial
of degree $2-a$ in $\xi$, hence has parity $(-1)^a$. In particular
$b_{-2}=q_2^{-1}$ is even. Assume that $b_{-2-b}$ has parity $(-1)^b$
for $0\leq b<h$. The exclusion in \eqref{inverse} ensures that all
inverse symbols on the right have $b<h$. The parity of each product in
that sum is
\[
 (-1)^{a+|\beta|}(-1)^b=(-1)^h,
 \qquad a+b+|\beta|=h.
\]
Multiplication by $-q_2^{-1}$ preserves this sign. This proves the
induction for the inverse symbols. The same count in \eqref{psymbol},
now including $b=h$, gives the asserted parity of $p_{-h}$.
Finally the term indexed by $\beta$ in \eqref{commgeneral} has sign
$(-1)^{q-|\beta|}(-1)^{|\beta|}=(-1)^q$ under reflection. Taking
$r=-q$ proves the claim.
\end{proof}

\begin{lemma}[Removing the Hardy projection]\label{lem:half}
In each summand of \eqref{alln}, the integrated trace with the first
factor projected by $\pi^+$ equals one half of the integrated trace
without the projection.
\end{lemma}
\begin{proof}
Fix the base point and an admissible tuple $(r,l,j,k,\alpha)$. Denote the
two unprojected factors by
\[
 X=\partial_s^j\partial_{\xi'}^\alpha\partial_z^k a_r(u),
 \qquad
 Y=\partial_{x'}^\alpha\partial_z^{j+1}\partial_s^k a_l(v).
\]
For $\xi'\ne0$, the recursion of Section~3 gives rational functions of
$z$ whose poles lie among the zeros of $|\xi|_g^2$. Positivity excludes
real zeros. The negative degrees of the commutator symbols imply decay
as $|z|\to\infty$ at fixed $\xi'$. Thus the partial fraction decomposition
has no polynomial part. Write $X=X^++X^-$, where $X^\pm$ contains the
poles in the corresponding open half-plane. Locally the two pole sets
remain separated. Differentiating a partial fraction in a parameter
changes its coefficient and possibly its pole order, and keeps its pole
in the same half-plane. The derivatives in the first factor of
\eqref{alln} therefore give precisely $X^+$.

Let $\mathcal R(\xi',z)=(-\xi',-z)$. By Lemma~\ref{lem:parity},
the reflection signs of $X,Y$ are respectively
$\epsilon_X=(-1)^{r-|\alpha|-k}$ and $\epsilon_Y=(-1)^{l-j-1}$.
Since $z\mapsto-z$ interchanges the two half-planes, uniqueness of the
partial fractions gives
\[
 X^+\circ\mathcal R=\epsilon_X X^-,
 \qquad Y\circ\mathcal R=\epsilon_Y Y,
 \qquad \epsilon_X\epsilon_Y=(-1)^{-n}=1.
\]
The last equality uses the order constraint in \eqref{alln} and the
evenness of $n$. With $\dd\mu=\dd z\,\sigma(\xi')$ on
$S^{n-2}\times\mathbb R$, change variables by $\mathcal R$ to obtain
\[
 \int\tr(X^+Y)\,\dd\mu
 =\int\tr(X^-Y)\,\dd\mu
 =\tfrac12\int\tr(XY)\,\dd\mu.
\]
The reflection preserves the positive measure. In general the equality
requires integration over both $\xi'$ and $z$.
\end{proof}

For a matrix-valued function $T$ homogeneous of degree $-n$ set
\begin{equation}
 \av(T)=\int_{|\xi'|=1}\int_{\mathbb R}
             \tr T(\xi',z)\,\dd z\,\sigma(\xi').
\end{equation}
In a fixed chart we take the Euclidean coordinate sphere in this formula.
Indeed, integration in $z$ first produces a function of $\xi'$ homogeneous
of degree $1-n$. Under a radial change of section $\theta\mapsto
R(\theta)\theta$ the contraction of the tangential coordinate volume form
with the radial vector field acquires the factor $R^{n-1}$, which cancels
the factor $R^{1-n}$ of that function. In particular, tangential base
derivatives can be taken with the integration surface fixed.

For functions smooth off the origin there is also a useful expression on
the full unit sphere. Put $\xi'=\theta\in S^{n-2}$, $z=\cot\phi$, with
$0<\phi<\pi$. Then
\[
 T(\theta,\cot\phi)
 =(\sin\phi)^nT(\sin\phi\,\theta,\cos\phi),
 \qquad |\dd z|=(\sin\phi)^{-2}\dd\phi.
\]
The remaining power $(\sin\phi)^{n-2}$ is exactly the spherical Jacobian,
which gives
\[
 \av(T)=\int_{S^{n-1}}\tr T(\omega)\,\dd S(\omega).
\]
This identity
also justifies differentiation in the base point by smoothness on the
compact sphere.

Integration by parts in $z$ has no end term for the products below.
For tangential covariables we shall use
\begin{equation}\label{covibp}
 \av(\partial_{\xi_a}H)=0
 \quad\text{if $H$ is homogeneous of degree $1-n$},\qquad a<n.
\end{equation}
Here $H$ is smooth away from the origin. To see the radial contribution
explicitly, put $d=n-1$, $\xi'=r\theta$, and let
$Y_a=e_a-\theta_a\theta$ on $S^{d-1}$. At $r=1$,
$\partial_{\xi_a}H=Y_a(H)+\theta_a\partial_rH$.
The tangential part of the derivative of $Y_a$ in any unit tangent
direction $E$ is $-\theta_a E$. Thus
$\diver_{S^{d-1}}Y_a=-(d-1)\theta_a$. Integrating the tangential
derivative and then applying Euler's identity gives, entry by entry,
\[
 \begin{aligned}
 \int_{S^{d-1}}\partial_{\xi_a}H\,\dd S
 &=\int_{S^{d-1}}\theta_a\big((d-1)H+\partial_r H\big)\,\dd S\\
 &=-\int_{S^{d-1}}\theta_a\,\partial_z(zH)\,\dd S,
 \end{aligned}
\]
since $\partial_rH+z\partial_zH=(1-n)H$ at $r=1$.
For $n\geq4$, $zH=O(|z|^{2-n})$ at infinity, proving \eqref{covibp}.
The identity also follows in every dimension $n\geq2$ by applying the
divergence theorem to $(\tr H)e_a$ on $1\leq|\xi|\leq2$.
The two radial fluxes cancel by homogeneity and the volume integral is
$(\log 2)\av(\partial_{\xi_a}H)$. In dimension two the boundary sum itself
is empty.

\begin{theorem}[A finite divergence expression]\label{thm:divergence}
In every even dimension, put in each summand of \eqref{alln}
\begin{equation}
 \begin{aligned}
 U&=\partial_{\xi'}^\alpha\partial_s^j\partial_z^k a_r(u),
 & V&=\partial_z^{j+1}\partial_s^k a_l(v),\\
 d_{\alpha jk}&=\frac{(-i)^{|\alpha|+j+k+1}}{\alpha!(j+k+1)!}.
 \end{aligned}
\end{equation}
Then, with the same index set as in \eqref{alln},
\begin{equation}\label{divformula}
 \boxed{\Om_{n-1}(u,v)=\frac{\rho_n}{4}
 \sum d_{\alpha jk}\av\left[
 U\partial_{x'}^\alpha V-(-1)^{|\alpha|}(\partial_{x'}^\alpha U)V
 \right]\dd x'.}
\end{equation}
All terms with $\alpha=0$ cancel. Each remaining bracket is a tangential
divergence. For a closed smooth boundary and arbitrary smooth $u,v$,
\begin{equation}\label{zeroint}
 \int_\Sigma\Om_{n-1}(u,v)=0.
\end{equation}
\end{theorem}
\begin{proof}
Lemma~\ref{lem:half} contributes a factor $1/2$ to \eqref{alln}.
Theorem~\ref{thm:extension} permits us to average the resulting density
with the density obtained by interchanging $u$ and $v$. This symmetry
applies to the entire sum. In the interchanged sum use the bijection
$(r,l,j,k,\alpha)\mapsto(l,r,k,j,\alpha)$, which preserves the order
constraint and $d_{\alpha jk}$. Put
\[
 A=\partial_s^j\partial_z^k a_r(u),\qquad
 B=\partial_s^k\partial_z^j a_l(v),\qquad h=|\alpha|.
\]
The original integral is
$T=\av[(\partial_{\xi'}^\alpha A)(\partial_{x'}^\alpha\partial_zB)]$.
The integral paired with it becomes
\[
 \begin{aligned}
 T'&=\av[(\partial_{\xi'}^\alpha B)(\partial_{x'}^\alpha\partial_z A)]\\
   &=-\av[(\partial_{\xi'}^\alpha\partial_zB)(\partial_{x'}^\alpha A)]\\
   &=-(-1)^h\av[(\partial_z B)(\partial_{\xi'}^\alpha\partial_{x'}^\alpha A)]\\
   &=-(-1)^h\av[(\partial_{x'}^\alpha U)V].
 \end{aligned}
\]
The first minus sign comes from integration in $z$. For each of the
next $h$ transfers, removing the derivative to be transferred from the
product raises its degree from $-n$ to $1-n$. Equation~\eqref{covibp}
and the product rule therefore supply one minus sign at every transfer.
The last line uses cyclicity of the matrix trace. No base derivative has
been integrated by parts. Since $T=\av[U\partial_{x'}^\alpha V]$, the
factor $1/2$ from averaging gives \eqref{divformula}.

For $h=0$ the bracket vanishes. For $h\geq1$ choose a list
$i_1,\ldots,i_h$ containing each tangential index $a$ exactly $\alpha_a$
times and write $\partial_i=\partial_{x_i}$. With an empty product of
derivatives understood as the identity, the Lagrange identity reads
\begin{equation}\label{lagrange}
 \begin{aligned}
 &U\partial_{i_1}\cdots\partial_{i_h}V
    -(-1)^h(\partial_{i_1}\cdots\partial_{i_h}U)V\\
 &\quad=\sum_{b=1}^h(-1)^{b-1}\partial_{i_b}
 \left[(\partial_{i_1}\cdots\partial_{i_{b-1}}U)
       (\partial_{i_{b+1}}\cdots\partial_{i_h}V)\right].
 \end{aligned}
\end{equation}
Indeed, put $E_b=(\partial_{i_1}\cdots\partial_{i_b}U)
(\partial_{i_{b+1}}\cdots\partial_{i_h}V)$ for $0\leq b\leq h$.
The $b$th differentiated product on the right contributes
$(-1)^{b-1}(E_b+E_{b-1})$. All interior terms cancel, leaving
$E_0-(-1)^hE_h$. The order of the matrices is unchanged. For $h=1$
the formula is simply $\partial_{i_1}(UV)$. Applying $\av$ and bringing
the outer base derivatives outside the integral gives a local expression
$\sum_{a<n}\partial_a C^a(u,v)\,\dd x'$ for the density. Every component
$C^a$ is a bilinear differential expression in boundary jets.

To pass to the global integral, take a finite partition of unity
$\{\chi_\lambda\}$ on $\Sigma$ with each support compactly contained in
a boundary chart $W_\lambda$. In the fixed collar set
$u_\lambda(x',s)=\chi_\lambda(x')\eta(s)u(x',s)$, where the smooth
cutoff $\eta$ equals one near $s=0$ and vanishes near the other end of
the collar. Extend by zero. Since $\sum_\lambda u_\lambda=u$ in a
neighborhood of $\Sigma$, locality and bilinearity give
\[
 \int_\Sigma\Om_{n-1}(u,v)
 =\sum_\lambda\int_{W_\lambda}
       \sum_{a<n}\partial_a C^a(u_\lambda,v)\,\dd x'=0.
\]
Each current on the right has compact support in its chart, as all jets of
$u_\lambda$ vanish off $\operatorname{supp}\chi_\lambda$ on the boundary.
The partition acts on the first argument before differentiation, so the
calculation includes the derivatives of the cutoffs. This proves
\eqref{zeroint} without a transformation law for the coordinate currents.
\end{proof}

\section{Four dimensions: calculation of all five symbol cases}

\subsection{The five cases and both commutator symbols}
Take $n=4$, write $p=p_0$ and $q=p_{-1}$, and let indices on $p,q$
denote covariable derivatives. Indices on a function denote coordinate
derivatives. With repeated indices summed from $1$ to $4$,
\eqref{commgeneral} gives
\begin{align}
 a_{-1}(u)&=-i p_i u_i,\label{a1}\\
 a_{-2}(u)&=-i q_i u_i-\tfrac12p_{ij}u_{ij}.\label{a2}
\end{align}
In the first line the only terms have $|\beta|=1$ and involve $p$.
In the second line the terms with $|\beta|=1$ involve $q$, while the
terms with $|\beta|=2$ involve $p$ and give
\[
 -\tfrac12\sum_i p_{ii}u_{ii}-\sum_{i<j}p_{ij}u_{ij}
 =-\tfrac12\sum_{i,j}p_{ij}u_{ij}.
\]
Here $D_iD_j=-\partial_i\partial_j$ and the off-diagonal entries in
the full sum occur twice.

Set $r=-1-\lambda$, $l=-1-\mu$. The boundary order equation becomes
$\lambda+\mu+j+k+|\alpha|=1$. Exactly one of these five nonnegative
integers equals one. In the first row below the three possible
multi-indices of length one give a sum over the tangential directions.
\begin{center}
\begin{tabular}{c|c|c|c|c}
case & $(r,l)$ & $j$ & $k$ & $|\alpha|$\\\hline
I   & $(-1,-1)$ &0&0&1\\
II  & $(-1,-1)$ &1&0&0\\
III & $(-1,-1)$ &0&1&0\\
IV  & $(-2,-1)$ &0&0&0\\
V   & $(-1,-2)$ &0&0&0
\end{tabular}
\end{center}
Write $a=a_{-1}(u)$, $b=a_{-1}(v)$ and use $c$ for a tangential
index. Before the Hardy reduction the scalar factors $d_{\alpha jk}$
are $-1$, $-1/2$, $-1/2$, $-i$, $-i$, respectively. In II and III the
denominator $(j+k+1)!$ is $2!$. Applying Lemma~\ref{lem:half} and
suppressing $\dd x'$ gives
\begin{align}
 \mathrm{I}(u,v)&=-\frac{\rho_4}{2}\sum_{c=1}^3
             \av[(\partial_{\xi_c}a)(\partial_c\partial_z b)],\\
 \mathrm{II}(u,v)&=-\frac{\rho_4}{4}\av[(\partial_sa)(\partial_z^2 b)],\\
 \mathrm{III}(u,v)&=-\frac{\rho_4}{4}\av[(\partial_z a)(\partial_z\partial_s b)],\\
 \mathrm{IV}(u,v)&=-\frac{i\rho_4}{2}\av[a_{-2}(u)\partial_z b],\\
 \mathrm{V}(u,v)&=-\frac{i\rho_4}{2}\av[a\partial_z a_{-2}(v)].
 \label{fivecases}
\end{align}

\subsection{Exact cancellation of the normal and subprincipal cases}
The normal integrations by parts yield
\begin{equation}\label{cancel}
 \mathrm{II}(u,v)=-\mathrm{III}(v,u),\qquad
 \mathrm{IV}(u,v)=-\mathrm{V}(v,u).
\end{equation}
Indeed, applying the product rule under the integral and using cyclicity
gives
\[
 \begin{aligned}
 \av[(\partial_sa)(\partial_z^2 b)]
   &=-\av[(\partial_z\partial_sa)(\partial_z b)]
    =-\av[(\partial_z b)(\partial_z\partial_sa)],\\
 \av[a_{-2}(u)\partial_z b]
   &=-\av[(\partial_z a_{-2}(u))b]
    =-\av[b\partial_z a_{-2}(u)].
 \end{aligned}
\]
The differentiated products have vanishing limits at both ends of the
real line. These equalities include the whole expression
$\partial_sa=-i\sum_i((\partial_s p_i)u_i+p_i u_{is})$ and both terms
of \eqref{a2}. In particular $\partial_s p_i$ may contain the first
normal derivative of the metric. The sum of II through V is antisymmetric
in $u,v$. The entire density is symmetric by Theorem~\ref{thm:extension},
so averaging the two ordered sums gives
\begin{equation}\label{onlyI}
 \Om_3(u,v)=\tfrac12\{\mathrm{I}(u,v)+\mathrm{I}(v,u)\}\dd x'.
\end{equation}
Individual terms in either ordered sum can be nonzero. The cancellation
eliminates the entire dependence on the coefficient $q$ without any
approximation of the complete symbol.

\subsection{Boundary normal coordinates}
Fix a boundary point $x_0$. Choose normal coordinates for $\gamma$ on
$\Sigma$ centered at $x_0$, and carry them along the inward unit-speed
normal geodesics. The Gauss lemma gives $g=\dd s^2+\gamma_s$.
For the metric \eqref{lapse} the initial velocity is
$N_0^{-1}\partial_t$, where $N_0=N|_\Sigma$. Thus a multiplier constant
in $t$ and a multiplier constant in $s$ with the same boundary value
have identical first jets at $\Sigma$. The order equation just used
allows at most one normal derivative of the left multiplier. Consequently
this coordinate computation gives the boundary member of the prescribed
pair.

Use $n=4$ as the normal index and put $L(X,Y)=g(\nabla_X\nu,Y)$.
The tangential coordinates are normal at $x_0$ and $g_{an}=0$,
$g_{nn}=1$ throughout the geodesic collar. Since
$[\partial_s,\partial_a]=0$, metric compatibility and vanishing torsion
give $\partial_s g_{ab}=L_{ab}+L_{ba}$. At $x_0$ we therefore have
\begin{equation}
 g_{ij}=\delta_{ij},\qquad \partial_ag_{ij}=0\ (a<4),\qquad
 \partial_s\gamma_{ab}=2L_{ab}.
\end{equation}
Use the coordinate exterior frame. In this frame the principal symbol
depends algebraically on $g^{ij}$ and $\xi$ through exterior and interior
multiplication and the squared norm of $\xi$. Hence all tangential base
derivatives of first order of $p$ and of its covariable derivatives
vanish at $x_0$. In particular,
\[
 \partial_{\xi_c}a=-i\sum_i p_{ic}u_i,\qquad
 \partial_c\partial_z b
 =-i\sum_j\big((\partial_c p_{jn})v_j+p_{jn}v_{jc}\big)
 =-i\sum_j p_{jn}v_{jc}.
\]
The sign $(-i)^2=-1$ cancels the minus sign of case I. Since
$\dd V_\gamma=\dd x'$ at $x_0$, \eqref{onlyI} gives, relabelling $c$ as $a$,
\begin{equation}\label{tensorreduce}
 \begin{aligned}
 \frac{\Om_3(u,v)}{\dd V_\gamma}
 &=\frac{\rho_4}{4}\sum_{a=1}^3\sum_{i,j=1}^4
          J_{iajn}(u_i v_{ja}+v_i u_{ja}),\\
 J_{iajn}&=\av(p_{ia}p_{jn}).
 \end{aligned}
\end{equation}
The normal components of the first derivatives and all mixed derivatives
in this expression remain unrestricted.

\subsection{The middle-form trace kernel}
Let $\varepsilon(\xi)$ denote exterior multiplication by $\xi$ and
$\iota(\xi)$ contraction by its metric dual. The principal symbols of
$\dd$ and $\delta$ are $i\varepsilon(\xi)$ and $-i\iota(\xi)$.
Using $\varepsilon(\xi)\iota(\xi)+\iota(\xi)\varepsilon(\xi)=|\xi|^2 I$
in the numerator and denominator of \eqref{F} gives on $\Lambda^2\mathbb R^4$
\begin{equation}
 p(\xi)=\frac{2\varepsilon(\xi)\iota(\xi)}{|\xi|^2}-I.
\end{equation}
For a unit covector $\omega$, $\Pi_\omega=\varepsilon(\omega)\iota(\omega)$
is the orthogonal projection onto $\omega\wedge\omega^\perp$. It is the
identity on forms containing $\omega$ and zero on
$\Lambda^2\omega^\perp$, both spaces having dimension three.
The trace kernel is
\begin{equation}\label{kernel}
 \tr\{p(\xi)p(\eta)\}
 =8\frac{\langle\xi,\eta\rangle^2}{|\xi|^2|\eta|^2}-2.
\end{equation}
To compute it, use an orthonormal basis with
$\xi/|\xi|=e_1$ and $\eta/|\eta|=\cos\theta\,e_1+\sin\theta\,e_2$.
The trace of $\Pi_{e_1}\Pi_{\eta/|\eta|}$ is the sum of the diagonal
entries of the second projection on $e_1\wedge e_j$, $j=2,3,4$.
These entries are $1,\cos^2\theta,\cos^2\theta$, respectively, as is
seen by taking the squared norms of the contractions by $\eta/|\eta|$.
Expanding the product of the two reflections gives
$4(1+2\cos^2\theta)-2\cdot3-2\cdot3+6=8\cos^2\theta-2$.

Temporarily allow all four indices of $J_{ijkl}=\av(p_{ij}p_{kl})$
to range from $1$ to $4$. Its integrand is homogeneous of degree $-4$,
so Section~4 identifies this integral with the round $S^3$ integral.
We claim
\begin{equation}\label{Jtensor}
 J_{iajn}=32\pi^2
 (\delta_{ia}\delta_{jn}+\delta_{ij}\delta_{an}+\delta_{in}\delta_{aj}).
\end{equation}
First, $J$ is symmetric within each pair of indices, and integration
by parts in the covariables gives
\[
 \av(p_{ij}p_{kl})=-\av(p_i p_{jkl})=\av(p_{ik}p_{jl}).
\]
For the tangential indices this uses \eqref{covibp} on products of
degree $-3$. For the normal index it is ordinary integration in $z$.
The three adjacent transpositions just obtained generate all permutations.
Moreover \eqref{kernel} is invariant under simultaneous orthogonal
transformations of the two arguments, and the sphere measure is invariant.
Thus the homogeneous polynomial $J(v,v,v,v)$ is a constant multiple
of $|v|^4$. Polarization determines a symmetric four-tensor from this
polynomial. The sum of the three products of Kronecker symbols in
\eqref{Jtensor} evaluates to $3|v|^4$, so its coefficient is determined
by the single component $J_{1414}$.

We compute that component without choosing matrices on the six-dimensional
exterior space. Put $r=|\xi|$, $\omega=\xi/r$ and
$P=P(\xi)=\omega\omega^{\mathsf T}$, the rank-one projection on
$\mathbb R^4$. The quotient in \eqref{kernel} is
$\tr_4(P(\xi)P(\eta))$. Differentiating the two arguments independently
before setting them equal gives
\[
 \tr_{\Lambda^2}(p_{ij}p_{kl})=8\tr_4(P_{ij}P_{kl}).
\]
Let $R=I-2P$ and $E_{ij}=e_i e_j^{\mathsf T}+e_j e_i^{\mathsf T}$.
Differentiating $r^2P=\xi\xi^{\mathsf T}$ once and then twice yields
\[
 \begin{aligned}
 rP_i&=e_i\omega^{\mathsf T}+\omega e_i^{\mathsf T}-2\omega_iP,\\
 r^2P_{ij}&=E_{ij}-2\delta_{ij}P-2\xi_iP_j-2\xi_jP_i\\
          &=E_{ij}-2(PE_{ij}+E_{ij}P)+4PE_{ij}P-2\delta_{ij}P\\
          &=R E_{ij}R-2\delta_{ij}P .
 \end{aligned}
\]
For $i=1,j=4$ the last term disappears. Since $R^2=I$ and
$E_{14}^2=e_1e_1^{\mathsf T}+e_4e_4^{\mathsf T}$, we obtain
\begin{equation}\label{rational}
 \begin{aligned}
 \tr(p_{14}(\xi)p_{14}(\xi))
 &=\left.\partial_{\xi_1}\partial_{\xi_4}\partial_{\eta_1}\partial_{\eta_4}
 \left(8\frac{\langle\xi,\eta\rangle^2}{|\xi|^2|\eta|^2}-2\right)
 \right|_{\eta=\xi}\\
 &=\frac{8}{r^4}\tr_4(E_{14}^2)=\frac{16}{|\xi|^4}.
 \end{aligned}
\end{equation}
For a componentwise evaluation one can instead expand the differentiated
kernel into monomials. Separating the radial part of
$\int_{\mathbb R^4} e^{-|\xi|^2}\xi^{2\alpha}\,\dd\xi$ gives
\[
 \int_{S^3}\xi^{2\alpha}\,\dd S
 =\frac{2\prod_{j=1}^4\Gamma(\alpha_j+\tfrac12)}{\Gamma(|\alpha|+2)}.
\]
Reflection in the corresponding coordinate makes every odd moment
zero. In particular $|S^3|=2\pi^2$. Equation~\eqref{rational} now gives
$J_{1414}=16|S^3|=32\pi^2$. Equivalently, on the cylinder
the same computation gives
$16|S^2|\int_{\mathbb R}(1+z^2)^{-2}\dd z=16\cdot4\pi\cdot\pi/2$.
The tensor in parentheses in \eqref{Jtensor} has component $1414$
equal to one. This proves \eqref{Jtensor} and in particular gives
$J_{1111}=96\pi^2$, $J_{1144}=J_{1122}=32\pi^2$ and $J_{1234}=0$.

\subsection{Contraction and the geometric answer}
Since $a<4$ and $n=4$, $\delta_{an}=0$. The other two contractions in
\eqref{Jtensor} set $(i,j)=(a,n)$ and $(i,j)=(n,a)$, respectively.
For example, $\sum_{i,j}\delta_{ia}\delta_{jn}u_i v_{ja}=u_a v_{na}$.
Combining the two orders of the functions and multiplying $32\pi^2$
by $\rho_4/4$ in \eqref{tensorreduce} gives
\begin{equation}\label{coordinateanswer}
 \frac{\Om_3(u,v)}{\dd V_\gamma}
 =8\pi^2\rho_4\sum_{a=1}^3
 \big(u_av_{na}+u_nv_{aa}+v_au_{na}+v_nu_{aa}\big).
\end{equation}

\begin{theorem}[Four-dimensional evaluation]\label{thm:four}
For every smooth four-dimensional metric \eqref{lapse} and arbitrary
smooth $u,v$, the boundary density defined by \eqref{alln} is
\eqref{main}, with $c_4$ as in \eqref{constant}. In terms of ambient
Hessians and $L(X,Y)=g(\nabla_X\nu,Y)$, it is
\begin{align}\label{geometric}
 \frac{\Om_3(u,v)}{c_4\dd V_\gamma}
 ={}&(\nu u)\overline\Delta v+(\nu v)\overline\Delta u\notag\\
    &+\nabla^2u(\nu,\nabla^\Sigma v)+\nabla^2v(\nu,\nabla^\Sigma u)\notag\\
    &+2L(\nabla^\Sigma u,\nabla^\Sigma v),
\end{align}
where $\overline\Delta=\diver_\Sigma\nabla^\Sigma$ has the nonpositive
sign convention.
\end{theorem}
\begin{proof}
At $x_0$ the induced Christoffel symbols vanish, and $\nu=\partial_s$
along the boundary in the chosen collar. Hence $u_{na}=\partial_a(\nu u)$
and $\sum_a v_{aa}=\overline\Delta(v|_\Sigma)$ at that point.
The sum in \eqref{coordinateanswer} is
\[
 \sum_{a=1}^3\partial_a(u_n v_a+v_n u_a)
 =\diver_\Sigma\big((\nu u)\nabla^\Sigma v+(\nu v)\nabla^\Sigma u\big)
 \quad\text{at }x_0.
\]
This equality at an arbitrary point proves \eqref{main}. For every
tangential vector $X$, the definition of the ambient Hessian gives
\[
 X(\nu u)=\nabla^2u(X,\nu)+\dd u(\nabla_X\nu)
         =\nabla^2u(X,\nu)+L(X,\nabla^\Sigma u),
\]
because $g(\nabla_X\nu,\nu)=\tfrac12 X g(\nu,\nu)=0$.
Apply this identity with $X=\nabla^\Sigma v$ and then interchange the
functions. In the product rule for the divergence, the two derivatives
of the scalar coefficients contribute the two mixed Hessians and,
by symmetry of $L$, twice the same second fundamental form. The
derivatives of the gradients give the two boundary Laplacians. This
proves \eqref{geometric}.
\end{proof}

\begin{corollary}[Resolution of the LMP vanishing conjecture]\label{cor:LMPconjecture}
In the setting of \cite[p.~49, Remark~1]{WangLMP}, for the four-dimensional warped metric $g=\dd t^2+h(t)^{-1}\gamma$ and
functions $f_1,f_2$ independent of $t$ near the boundary, one has
$\Om_3(f_1,f_2)=0$, with no restriction on $h'(0)$. More generally,
for every smooth collar metric the same pointwise conclusion holds if
$\nu f_1=\nu f_2=0$ along the whole boundary.
\end{corollary}
\begin{proof}
In the warped metric $\nu=\partial_t$ on $\Sigma$, so the assumed
independence implies that each normal derivative restricts to the zero
function. For a general metric the latter condition is assumed directly.
It forces both the boundary vector in \eqref{main} and all its tangential
derivatives to vanish. Equivalently, $\nabla^2f_i(X,\nu)$ then equals
$-L(X,\nabla^\Sigma f_i)$ for every tangential $X$, so the mixed Hessians
in \eqref{geometric} cancel the entire $2L$ term. The proof allows
arbitrary higher normal derivatives of the functions and arbitrary $L$.
\end{proof}

\section{The prescribed lapse metric, checks, and examples}
For \eqref{lapse} put $N_0=N|_\Sigma$ and $\gamma=\gamma_0$. All
quantities in boundary formulas below are evaluated at $t=0$. Orthogonality
to the slices and unit length give $\nu=N_0^{-1}\partial_t$. In boundary
coordinates the vector field $V=(\nu u)\nabla^\Sigma v+
(\nu v)\nabla^\Sigma u$ has components
\[
 V^a=\gamma^{ab}\left(\frac{u_t}{N_0}v_b+\frac{v_t}{N_0}u_b\right).
\]
The contracted Christoffel symbols of $\gamma$ satisfy
$\overline\Gamma^a_{ab}=\tfrac12\gamma^{ij}\partial_b\gamma_{ij}
=\partial_b\log\sqrt{\det\gamma}$, where $i,j$ here are tangential.
Thus $\diver_\Sigma V\,\dd V_\gamma
=\partial_a(\sqrt{\det\gamma}\,V^a)\dd x'$, and \eqref{main} gives
\begin{equation}\label{lapseanswer}
 \boxed{\Om_3(u,v)=c_4\partial_a
 \left[\sqrt{\det\gamma}\,\gamma^{ab}
 \left(\frac{u_t}{N_0}v_b+\frac{v_t}{N_0}u_b\right)\right]\dd x'.}
\end{equation}
Write $\overline\nabla=\nabla^\Sigma$ and use the boundary metric for
inner products. By the quotient rule,
$\overline\nabla(u_t/N_0)=N_0^{-1}\overline\nabla u_t-
u_tN_0^{-2}\overline\nabla N_0$. Applying the product rule to the two
parts of $V$ yields
\begin{align}\label{lapseexpanded}
 \frac{\Om_3(u,v)}{c_4\dd V_\gamma}
 ={}&\frac{1}{N_0}\big(u_t\overline\Delta v+v_t\overline\Delta u\big)
          \notag\\
 &+\frac{1}{N_0}\big(
  \langle\overline\nabla u_t,\overline\nabla v\rangle+
  \langle\overline\nabla v_t,\overline\nabla u\rangle\big)\notag\\
 &-\frac1{N_0^2}\left\langle\overline\nabla N_0,
  u_t\overline\nabla v+v_t\overline\nabla u\right\rangle.
\end{align}
The derivative of the lapse can be checked directly in the ambient
Hessian. Write $\dot\gamma_{ab}=\partial_t(\gamma_t)_{ab}|_{t=0}$.
The Christoffel formula and the vanishing cross terms $g_{at}=0$ give
\[
 \Gamma^t_{at}=\frac{\partial_a N_0}{N_0},\qquad
 \Gamma^b_{at}=\tfrac12\gamma^{bc}\dot\gamma_{ac},\qquad
 L_{ab}=\frac{1}{2N_0}\dot\gamma_{ab}.
\]
Indeed, differentiating $N^{-1}\partial_t$ tangentially cancels its
normal connection component, leaving $L_a{}^b\partial_b$.
Consequently
\[
 \begin{aligned}
 \nabla^2u(\partial_a,\nu)
 &=\frac{1}{N_0}\big(u_{at}-\Gamma^t_{at}u_t-\Gamma^b_{at}u_b\big)\\
 &=\frac{u_{at}}{N_0}
    -\frac{u_t\,\partial_aN_0}{N_0^2}-L_a{}^b u_b .
 \end{aligned}
\]
Pairing this identity with $\overline\nabla v$ and adding the result for the reversed pair gives $-2L(\overline\nabla u,\overline\nabla v)$.
It cancels the last term of \eqref{geometric} for every symmetric
$\dot\gamma$. The tangential derivatives of $N_0$ survive exactly as
in \eqref{lapseexpanded}.

\subsection{Direct conformal verification}
Let $\widehat g=e^{2\omega}g$ and use $\omega$ also for its restriction
to $\Sigma$. The normal line is unchanged, the induced inverse metric
acquires the factor $e^{-2\omega}$, and the boundary dimension is three.
It follows that
\[
 \widehat\nu u=e^{-\omega}\nu u,\qquad
 \widehat{\nabla^\Sigma}u=e^{-2\omega}\nabla^\Sigma u,\qquad
 \widehat V=e^{-3\omega}V,\qquad
 \dd V_{\widehat\gamma}=e^{3\omega}\dd V_\gamma.
\]
In the coordinate divergence the two exponential factors cancel inside
the derivative, giving
\[
 \begin{aligned}
 \diver_{\widehat\gamma}\widehat V\,\dd V_{\widehat\gamma}
 &=\partial_a\big(e^{3\omega}\sqrt{\det\gamma}\,
                         e^{-3\omega}V^a\big)\dd x'\\
 &=\diver_\gamma V\,\dd V_\gamma .
 \end{aligned}
\]
Thus the density is pointwise conformally invariant. In the lapse
formula the same cancellation comes from
$\widehat N_0=e^\omega N_0$ and
$\sqrt{\det\widehat\gamma}\,\widehat\gamma^{ab}
=e^\omega\sqrt{\det\gamma}\,\gamma^{ab}$. This permits arbitrary
tangential variation of $\omega$.

\subsection{An exact local check of the five terms}
In a Euclidean half-space with inward coordinate $s=x^4$ put
$f=x^1$ and $h=x^1s$. We compute both ordered sums at the origin.
The flat coefficient $q=p_{-1}$ vanishes, as the constant-coefficient
Hodge Laplacian has inverse symbol $|\xi|^{-2}I$ modulo smoothing terms
and the numerator in \eqref{F} has only its second-order part.
For $a_w=a_{-1}(w)$ and $b_w=a_{-2}(w)$,
\eqref{a1}--\eqref{a2} give near the origin
\[
 \begin{aligned}
 a_f&=-ip_1, & b_f&=0,\\
 a_h&=-i(sp_1+x^1p_n), & b_h&=-\tfrac12(p_{1n}+p_{n1})=-p_{1n}.
 \end{aligned}
\]
Here $n=4$. The two mixed derivatives $h_{1n}$ and $h_{n1}$ are both
one. At the origin $a_h$ and all its pure covariable derivatives vanish.
The base derivatives must be taken before evaluation, giving
$\partial_s a_h=-ip_1$ and $\partial_c a_h=-i\delta_{c1}p_n$ for $c<4$.

Define three unprojected integrals
\[
 A=\av(p_{11}p_{nn}),\qquad
 B=\av(p_{1n}p_{1n}),\qquad C=\av(p_1p_{1nn}).
\]
Integration in $\xi_1$ using \eqref{covibp} gives $A=-C$. Integration
in $z$ gives $C=-B$, and \eqref{rational} gives $B=32\pi^2$.
For $(f,h)$ the only nonzero terms of \eqref{fivecases} and the four
preceding formulas are
\[
 \begin{aligned}
 \mathrm{I}(f,h)/\rho_4
   &=-\tfrac12\av[(-ip_{11})(-ip_{nn})]=A/2,\\
 \mathrm{III}(f,h)/\rho_4
   &=-\tfrac14\av[(-ip_{1n})(-ip_{1n})]=B/4,\\
 \mathrm{V}(f,h)/\rho_4
   &=-\tfrac{i}{2}\av[(-ip_1)(-p_{1nn})]=C/2 .
 \end{aligned}
\]
In this order II and IV vanish because $\partial_s a_f=b_f=0$.
For $(h,f)$ the derivatives of $a_f$ in the base vanish and $b_f=0$,
so I, III and V vanish. The remaining two terms are
\[
 \begin{aligned}
 \mathrm{II}(h,f)/\rho_4
   &=-\tfrac14\av[(-ip_1)(-ip_{1nn})]=C/4,\\
 \mathrm{IV}(h,f)/\rho_4
   &=-\tfrac{i}{2}\av[(-p_{1n})(-ip_{1n})]=B/2 .
 \end{aligned}
\]
In units of $\rho_4\pi^2$ the two rows are therefore
\begin{center}
\begin{tabular}{c|rrrrr|r}
pair & I & II & III & IV & V & total\\\hline
$(x^1,x^1s)$ &16&0&8&0&$-16$&8\\
$(x^1s,x^1)$ &0&$-8$&0&16&0&8
\end{tabular}
\end{center}
The symmetric average of case I alone gives $(16+0)/2=8$ in these
units. Geometrically, $h|_\Sigma=0$, $\nu h=x^1$, $\nu f=0$, and
$\overline\nabla f=\partial_1$. The boundary vector is $x^1\partial_1$,
whose divergence equals one. This gives $c_4$ in agreement with both
ordered sums.

For a direct check of the factor from the Hardy projection, denote by
$A_+,B_+,C_+$ the same three integrals with the first factor projected.
On $|\xi'|=1$ the partial fractions and their parameter derivatives
decay at least as $|z|^{-1}$, and the unprojected second factors have
degree at most $-2$. The cylinder argument for \eqref{covibp} applies
to the products used here, which are smooth for $\xi'\ne0$ and have
vanishing end terms. As the projection commutes with the indicated
derivatives, $A_+=-C_+=B_+$. We evaluate $B_+$ directly at the poles.
Use the rank-one projection $P$ of Section~5, let $r'=|\xi'|$, and put
$W_\pm=(\xi',\pm i r')^{\mathsf T}$ as column vectors. Partial fractions
in the last variable give
\[
 P(\xi',z)=e_ne_n^{\mathsf T}+P^++P^-,
 \qquad
 P^\pm=\frac{W_\pm W_\pm^{\mathsf T}}
                  {(\pm2i r')(z\mp i r')}.
\]
The constant is the limit at infinity and the two numerators follow
by taking residues at $z=\pm i r'$. Let
$M_\pm=\partial_{\xi_1}\partial_z P^\pm$. For either sign, writing
$W=W_\pm$ and $W_1=\partial_{\xi_1}W$, the matrix $M_\pm$ is a
linear combination of $WW^{\mathsf T}$ and
$W_1W^{\mathsf T}+WW_1^{\mathsf T}$. We use ordinary transpose,
so $W^{\mathsf T}W=0$ and differentiation gives $W^{\mathsf T}W_1=0$.
The identity
$\tr[(ab^{\mathsf T})(cd^{\mathsf T})]=(b^{\mathsf T}c)(d^{\mathsf T}a)$
then gives $\tr_4(M_\pm^2)=0$. Projecting the first argument of the
differentiated two-variable kernel before setting $\eta=\xi$ yields
\[
 \begin{aligned}
 \tr_{\Lambda^2}[(\pi_z^+p_{1n})p_{1n}]
 &=8\tr_4[M_+(M_++M_-)]\\
 &=4\tr_4[(M_++M_-)^2]
 =\frac{8}{(1+z^2)^2}\qquad (r'=1).
 \end{aligned}
\]
The final equality uses \eqref{rational}. Thus
$B_+=8\cdot4\pi\cdot\pi/2=16\pi^2$. In this particular mixed component
the factor $1/2$ holds even before integration. Lemma~\ref{lem:half}
requires only the integrated equality for the general summand.

\subsection{Nonzero local density and zero total integral}
On a torus collar with $2\pi$-periodic coordinates take
\[
 g=\dd s^2+\dd x^2+\dd y^2+\dd z^2,\qquad
 u=v=(1+s)\sin x.
\]
Here $z$ is a base coordinate. At $s=0$ we have $\nu u=\sin x$ and
$\overline\nabla u=\cos x\,\partial_x$. Hence
$V=2\sin x\cos x\,\partial_x=\sin(2x)\partial_x$ and
\begin{equation}
 \Om_3(u,u)=2c_4\cos(2x)\dd V_\gamma .
\end{equation}
The density is nonzero at $x=0$, while its integral over the torus
vanishes since $\int_0^{2\pi}\cos(2x)\dd x=0$. For the collar-constant
weight $w=\cos(2x)$, use
$\int_0^{2\pi}\cos^2(2x)\dd x=\pi$ to obtain
\begin{equation}
 \int_{T^3} w\Om_3(u,u)=2c_4(2\pi)^2\pi
       =8c_4\pi^3=64\rho_4\pi^5\ne0 .
\end{equation}
On a compact cylinder we may multiply $u,v$ by a cutoff equal to one
near this component and zero near the other component. All boundary jets
on the first component remain unchanged. For an arbitrary positive
$N_0(x')$ and the same standard flat metric $\gamma_0=\dd x^2+\dd y^2+\dd z^2$ we can prescribe the same boundary data
by setting $u=v=\sin x+tN_0(x')\sin x$ near $t=0$. Then
$u_t/N_0=v_t/N_0=\sin x$ on $\Sigma$. Equation~\eqref{lapseanswer}
reproduces the same density for any $\dot\gamma$, including anisotropic
first normal variations.

\subsection{What the calculation says about vanishing claims}
The condition $u_t=v_t=0$ along $\Sigma$ forces both coefficient functions
of the vector in \eqref{lapseanswer} to vanish identically. Vanishing of
these two values at a single point does not control their tangential
derivatives there. Indeed, in the flat example $(x^1,x^1s)$ both normal
derivatives vanish at the origin, yet the density there is
$c_4\dd V_\gamma$. The distinction explains the role of the hypothesis
in Corollary~\ref{cor:LMPconjecture}.

The trace-free second fundamental form
$L^\circ=L-\tfrac13(\tr_\gamma L)\gamma$ also illustrates why a
geometrically admissible expression need not occur in the residue.
Under a conformal change the second fundamental form transforms by
$\widehat L=e^\omega(L+(\nu\omega)\gamma)$, as follows by applying the
conformal connection formula to $e^{-\omega}\nu$. Taking the trace-free
part gives $\widehat L^\circ=e^\omega L^\circ$. The factors in
$L^\circ(\overline\nabla u,\overline\nabla v)\dd V_\gamma$ therefore
have total conformal weight $1-2-2+3=0$. At a point where
$L^\circ\ne0$, choose a tangential vector $X$ with $L^\circ(X,X)\ne0$
and a boundary function whose gradient there equals $X$. Extending it
constantly along the collar and taking both arguments equal to this
extension gives a nonzero value of that extrinsic density, whereas
\eqref{lapseanswer} vanishes. In particular, changing the warped metric
alone under the normal-independence assumption of \cite{WangLMP}
cannot create a nonzero boundary residue density.

For arbitrary normal-dependent data, Theorem~\ref{thm:divergence}
still gives zero unweighted integral. Any comparison with the
product-metric vanishing discussion in \cite{WangJGP} must specify both
the allowed test functions and whether the assertion concerns the
local density or its integral. With the symbol convention
\eqref{alln}, the half-space computation excludes universal pointwise
vanishing for normal-dependent data, even for a flat product metric.

\section{Ugalde's interior operator and the boundary obstruction}
We first recall how a local bilinear density determines an operator on a
closed manifold. Let $M$ be closed of even dimension $n$ and define
$P_n^U$ by
\begin{equation}\label{Udef}
 \int_M\Om_n(u,v)=\int_M uP_n^Uv\,\dd V_g.
\end{equation}
Write $E(u,v)$ for this pairing. Each summand of
$\Om_n(u,v)/\dd V_g$ contains at least one derivative of each argument.
Using covariant derivatives, one can therefore write the summands in the
form $\langle\nabla^a\dd u,C_{ab}\nabla^b\dd v\rangle$, where the
coefficients incorporate the tensor contractions. Moving the $a$
derivatives off $\dd u$ gives
\[
 E(u,v)=\int_M\langle\dd u,S_n\dd v\rangle\,\dd V_g,\qquad
 S_n=\sum_{a,b}(\nabla^a)^* C_{ab}\nabla^b.
\]
Thus $P_n^U=\delta S_n\dd$, where $\delta$ is the formal adjoint of
$\dd$. The symmetry of $E$ proves formal self-adjointness, and testing
against all $u$ proves uniqueness. For $\widehat g=e^{2\omega}g$, the
invariance of the density gives
\[
 \int_M u\big(e^{n\omega}\widehat P_n^Uv-P_n^Uv\big)\,\dd V_g=0
 \quad\text{for every }u.
\]
Consequently $\widehat P_n^U=e^{-n\omega}P_n^U$ on functions of weight
zero. The leading term is a constant multiple of $\Delta^{n/2}$.
Indeed, its symbol is a homogeneous orthogonally invariant polynomial of
degree $n$ in a single covector. The flat computation fixes the constant.
After normalization, the flat identity and the critical transformation
law give agreement with the critical GJMS operator on conformally flat
metrics \cite[Theorem 1.2 and Proposition 5.2]{Ugalde}. This argument
leaves open the comparison of curvature terms on general metrics.

The corresponding pointwise polarization identity is
\begin{equation}
 \frac{\Om_n(u,v)}{\dd V_g}
 =\tfrac12\big(uP_n^Uv+vP_n^Uu-P_n^U(uv)\big).
\end{equation}
With the normalization of \eqref{Udef}, write
$D(u)=[F,u]$ and $C(w,u,v)=\int_M w\Om_n(u,v)$. In terms of the
closed residue trace $\tau$ with the same normalization,
$C(w,u,v)=\tau(wD(u)D(v))$. This expression is symmetric in its last
two arguments. The Leibniz rule and cyclicity give
\[
 \begin{aligned}
 E(wu,v)&=C(u,w,v)+C(w,u,v),\\
 E(wv,u)&=C(v,w,u)+C(w,v,u),\\
 E(w,uv)&=C(v,w,u)+C(u,w,v).
 \end{aligned}
\]
For example, the term $\tau(D(w)uD(v))$ in the first line equals
$C(u,v,w)=C(u,w,v)$. Adding the first two lines and subtracting the
third gives $2C(w,u,v)$. Applying \eqref{Udef} to each term and varying
$w$ proves the pointwise identity. The freedom to vary $w$ is essential
for recovering the particular local representative of the density.

For a manifold with boundary, Theorem~\ref{thm:divergence} gives
\begin{equation}
 \int_\Sigma\Om_{n-1}(u,v)=0
\end{equation}
for all smooth $u,v$. We show that the same obstruction persists if one
retains the entire finite collection of normal derivatives. In the fixed
collar let $u_p=\partial_s^p u|_\Sigma$ and $v_q=\partial_s^q v|_\Sigma$.
Tangential integration by parts in \eqref{jetform} on the closed manifold
$\Sigma$ gives a finite matrix of differential operators $D_{pq}$ with
\[
 \int_\Sigma\Om_{n-1}(u,v)
   =\sum_{p,q}\int_\Sigma u_p D_{pq}v_q\,\dd V_\gamma .
\]
In fact, a term with coefficient $C_{pq}^{IJ}$ contributes
$(\nabla_\Sigma^I)^*(C_{pq}^{IJ}\nabla_\Sigma^J\,\cdot\,)$ to
$D_{pq}$, with the indicated contractions. The adjoint differentiates
the coefficient as well as the second argument.

For any $m$ and any smooth functions $h_0,\ldots,h_m$ on $\Sigma$ the
formula
\[
 u(x',s)=\chi(s)\sum_{p=0}^m\frac{s^p}{p!}h_p(x')
\]
realizes $u_p=h_p$ for $0\leq p\leq m$. Here $\chi$ equals one near
zero and vanishes before the end of the collar, so extension by zero
gives a smooth function on $M$. The same construction prescribes the
jets of $v$ independently. Keeping just one component on each side gives
$\int_\Sigma h D_{pq}k\,\dd V_\gamma=0$ for arbitrary $h,k$. Hence every
$D_{pq}$ vanishes. In particular, the unweighted prescription cannot
produce a nonzero scalar operator of order $n-1$ on boundary values.
This argument concerns the integrated pairing. The local density may
still depend on normal derivatives, which the two boundary values alone
do not determine.

\subsection{What survives with a multiplier in dimension four}
Use the inward unit normal $\nu$ and write $u_0=u|_\Sigma$,
$u_1=\nu u|_\Sigma$, with analogous notation for $v$. Let $w$ denote
the boundary value of a collar-constant multiplier. The identity
$w\diver_\Sigma V=\diver_\Sigma(wV)-\langle\overline\nabla w,V\rangle$
and \eqref{main} give
\begin{equation}
 \int_\Sigma w\Om_3(u,v)
 =-c_4\int_\Sigma\langle\overline\nabla w,
 u_1\overline\nabla v_0+v_1\overline\nabla u_0\rangle\,\dd V_\gamma.
\end{equation}
Moving the derivative off $u_0$ expresses this integral as the pairing
of $(u_0,u_1)$ with $\mathbb K_w(v_0,v_1)^{\mathsf T}$ in the direct sum
of two copies of $L^2(\Sigma,\dd V_\gamma)$, where
\begin{equation}\label{jetmatrix}
 \mathbb K_w=c_4\begin{pmatrix}
 0 & \diver_\Sigma(\,\cdot\,\overline\nabla w)\\
 -\langle\overline\nabla w,\overline\nabla(\,\cdot\,)\rangle&0
 \end{pmatrix}.
\end{equation}
Indeed, for real $w$, the off-diagonal operators before multiplication
by $c_4$ are formal adjoints, since
\[
 \int_\Sigma h\,\diver_\Sigma(k\overline\nabla w)\,\dd V_\gamma
 =-\int_\Sigma k\langle\overline\nabla w,\overline\nabla h\rangle
 \,\dd V_\gamma.
\]
In particular, the upper right entry contains the zeroth-order term
$c_4 k\overline\Delta w$ as well as
$c_4\langle\overline\nabla k,\overline\nabla w\rangle$.
The matrix is formally self-adjoint and has order at most one in the
jet variables.

For a direct test, prescribe $(u_0,u_1)=(0,1)$ and
$(v_0,v_1)=(w,0)$. In a geodesic collar one can take $u=s\chi(s)$ and
$v=w(x')\chi(s)$. Then
\[
 \int_\Sigma w\Om_3(u,v)
   =c_4\int_\Sigma w\overline\Delta w\,\dd V_\gamma
   =-c_4\int_\Sigma|\overline\nabla w|^2\,\dd V_\gamma .
\]
Replacing $u$ by zero preserves its boundary value and makes the pairing
zero. Thus for $c_4\ne0$ the matrix vanishes precisely when $w$ is
constant on each connected component. For every other real $w$ the
pairing detects data beyond the boundary values. The operator in
\eqref{jetmatrix} consequently acts on a pair of jets and depends on the
multiplier.

\section{Which higher boundary operators are appropriate?}
\subsection{The third-order Chang--Qing operator}
We now use the \emph{outward} unit normal $\eta=-\nu$ and set
$A(X,Y)=g(\nabla_X\eta,Y)$ and $H=\tr_\gamma A$. Thus $A=-L$ in the
notation of Theorem~\ref{thm:four}. The Laplacians
$\Delta_g=\diver_g\nabla$ and
$\overline\Delta=\diver_\Sigma\overline\nabla$ have the nonpositive
convention. Write $J=R_g/6$ in ambient dimension four. With these
conventions the Chang--Qing operator \cite{CQ} is
\begin{align}\label{CQ}
 P_3^{CQ}u={}&-\tfrac12\eta(\Delta_gu)-\overline\Delta(\eta u)
 +\left\langle A-\tfrac23H\gamma,\overline\nabla^2(u|_\Sigma)\right\rangle
 \notag\\
 &+\tfrac13\langle\overline\nabla H,\overline\nabla u\rangle
 -\big(\Ric_g(\eta,\eta)-2J\big)\eta u.
\end{align}
The barred Hessian is intrinsic to the boundary. In the notation of
\cite[Section 6, Lemma 6.3]{Case}, the boundary dimension is three and
$B^3_3=2P_3^{CQ}$. The critical covariance law is
\begin{equation}\label{CQcov}
 P_{3,e^{2\omega}g}^{CQ}u=e^{-3\omega|_\Sigma}P_{3,g}^{CQ}u.
\end{equation}
We derive the boundary terms and verify this law using the flux of the
Paneitz operator. Write $\Delta=\Delta_g$ and put
\[
 T=2\Ric_g-4Jg,\qquad K=A-\tfrac23H\gamma,\qquad
 Y_u=\nabla\Delta u+T^\sharp(\nabla u).
\]
Here a raised index turns a symmetric tensor into an endomorphism.
The critical Paneitz operator is
$P_4u=\diver_gY_u$ \cite{Paneitz}. Put $f=u|_\Sigma$ and $p=\eta u$.
Define the normal flux $N_u$ and a tangential divergence $D_u$ by
\[
 N_u=g(Y_u,\eta),\qquad
 D_u=2\diver_\Sigma\big(K^\sharp\overline\nabla f-\overline\nabla p\big).
\]
Contracting Codazzi with the stated choice of $A$ gives
$\diver_\Sigma A=\dd H+\Ric_g(\eta,\cdot)|_{T\Sigma}$.
Consequently $\diver_\Sigma K=\Ric_g(\eta,\cdot)|_{T\Sigma}
+\tfrac13\dd H$. The two expressions expand to
\[
 \begin{aligned}
 N_u&=\eta(\Delta u)+2\Ric_g(\eta,\overline\nabla f)
              +2\big(\Ric_g(\eta,\eta)-2J\big)p,\\
 D_u&=-2\overline\Delta p+2\langle K,\overline\nabla^2 f\rangle
             +2\Ric_g(\eta,\overline\nabla f)
             +\tfrac23\langle\overline\nabla H,\overline\nabla f\rangle .
 \end{aligned}
\]
Subtracting cancels the mixed Ricci terms and yields
$2P_3^{CQ}u=D_u-N_u$. This accounts for the signs and the factors in
\eqref{CQ}.

To prove \eqref{CQcov}, let $\widehat g=e^{2\omega}g$,
$w=\omega|_\Sigma$ and $r=\eta\omega$. The conformal connection formula
\[
 \widehat\nabla_X Z=\nabla_X Z+(X\omega)Z+(Z\omega)X
                 -g(X,Z)\nabla\omega
\]
gives $\widehat\eta=e^{-w}\eta$, $\widehat p=e^{-w}p$ and
\[
 \widehat A=e^w(A+r\gamma),\qquad
 \widehat H=e^{-w}(H+3r),\qquad
 \widehat K=e^w(K-r\gamma).
\]
Raising an index of $\widehat K$ contributes $e^{-2w}$. The boundary
gradient has the same factor, and
$\widehat{\diver}_\Sigma Z=e^{-3w}\diver_\Sigma(e^{3w}Z)$.
It follows that
\[
 \begin{aligned}
 e^{3w}\widehat D_u
 &=2\diver_\Sigma\big(K^\sharp\overline\nabla f
        -r\overline\nabla f-\overline\nabla p+p\overline\nabla w\big),\\
 e^{3w}\widehat D_u-D_u
 &=2\diver_\Sigma(p\overline\nabla w-r\overline\nabla f).
 \end{aligned}
\]
For the ambient flux the dimension-four formulas are
\[
 \begin{aligned}
 \widehat\Delta u&=e^{-2\omega}
       \big(\Delta u+2\langle\nabla\omega,\nabla u\rangle\big),\\
 \widehat{\Ric}&=\Ric-2\nabla^2\omega+2\dd\omega\otimes\dd\omega
              -(\Delta\omega+2|\nabla\omega|^2)g,\\
 e^{2\omega}\widehat J&=J-\Delta\omega-|\nabla\omega|^2,\\
 \widehat T&=T-4\nabla^2\omega+4\dd\omega\otimes\dd\omega
                     +2(\Delta\omega)g .
 \end{aligned}
\]
Inserting the first and last lines into the definition of $Y_u$ cancels
the terms quadratic in $\dd\omega$ and gives
\[
 \begin{aligned}
 \tfrac12 g(e^{4\omega}\widehat Y_u-Y_u,X)
   ={}&\nabla^2u(X,\nabla\omega)-\nabla^2\omega(X,\nabla u)\\
     &+(\Delta\omega)Xu-(\Delta u)X\omega .
 \end{aligned}
\]
In indices the one-form on the right is
$\nabla^i(\omega_i u_j-u_i\omega_j)$, with $u_i=\nabla_i u$ and
$\omega_i=\nabla_i\omega$. Its divergence vanishes by $\delta^2=0$
on forms. The ambient divergence transformation therefore gives
$\widehat P_4u=e^{-4\omega}P_4u$.

Taking $X=\eta$ in the flux formula gives
$(e^{3w}\widehat N_u-N_u)/2$ on the left. For tangential $X$ we have
\[
 \nabla^2u(\eta,X)=Xp-A(X,\overline\nabla f),\qquad
 \Delta u=\nabla^2u(\eta,\eta)+Hp+\overline\Delta f .
\]
The first identity follows by differentiating $\eta u$ along $X$.
The second follows by tracing the Gauss formula. Applying both identities
also to $\omega$, the two normal Hessians cancel, the terms $Hpr$ cancel,
and symmetry of $A$ cancels the mixed terms. This leaves
\[
 \begin{aligned}
 \tfrac12(e^{3w}\widehat N_u-N_u)
  &=\langle\overline\nabla p,\overline\nabla w\rangle
    -\langle\overline\nabla r,\overline\nabla f\rangle
    +p\overline\Delta w-r\overline\Delta f\\
  &=\diver_\Sigma(p\overline\nabla w-r\overline\nabla f).
 \end{aligned}
\]
The variations of $D_u$ and $N_u$ agree, proving \eqref{CQcov}.
In particular the proof allows both $w$ and $r$ to vary on $\Sigma$.

The four boundary operators of the critical Paneitz system are
\begin{align}
 B_0u&=u|_\Sigma,& B_1u&=\eta u,\\
 B_2u&=-\overline\Delta f+\nabla^2u(\eta,\eta)+\tfrac13Hp,
 & B_3u&=2P_3^{CQ}u.\label{boundarysystem}
\end{align}
For $k=0,1,3$ we have already seen that
$\widehat B_ku=e^{-kw}B_ku$. For the remaining case the connection
formula gives
\[
 \begin{aligned}
 e^{2w}\widehat{\overline\Delta} f
   &=\overline\Delta f+\langle\overline\nabla w,\overline\nabla f\rangle,\\
 e^{2w}\widehat\nabla^2u(\widehat\eta,\widehat\eta)
   &=\nabla^2u(\eta,\eta)-rp+
                \langle\overline\nabla w,\overline\nabla f\rangle,\\
 \tfrac13 e^{2w}\widehat H\widehat p&=\tfrac13Hp+rp .
 \end{aligned}
\]
The last two lines minus the first give $B_2u$. Thus all four
transformation laws hold with the same input weight zero.

To verify the Green pairing, write $h=v|_\Sigma$ and $q=\eta v$.
Integration by parts first in the divergence and then in the Laplacian
gives
\[
 \begin{aligned}
 \int_M uP_4v\,\dd V_g
  ={}&\int_M\big((\Delta u)(\Delta v)-T(\nabla u,\nabla v)\big)\,\dd V_g\\
     &+\int_\Sigma(fN_v-p\Delta v)\,\dd V_\gamma .
 \end{aligned}
\]
Define
\[
 \mathcal E_4(u,v)=\int_M uP_4v\,\dd V_g
 +\int_\Sigma\big(B_0u\,B_3v+B_1u\,B_2v\big)\,\dd V_\gamma .
\]
Since $N_v+B_3v=D_v$ and
$B_2v-\Delta v=-2\overline\Delta h-\tfrac23Hq$, the resulting boundary
integrand is $fD_v-2p\overline\Delta h-\tfrac23Hpq$.
Tangential integration by parts yields
\[
 \begin{aligned}
 \mathcal E_4(u,v)
  ={}&\int_M\big((\Delta u)(\Delta v)-T(\nabla u,\nabla v)\big)\,\dd V_g\\
   &+2\int_\Sigma\big(\langle\overline\nabla f,\overline\nabla q\rangle
                  +\langle\overline\nabla h,\overline\nabla p\rangle\big)
                  \,\dd V_\gamma\\
   &-2\int_\Sigma\big(K(\overline\nabla f,\overline\nabla h)
                              +\tfrac13Hpq\big)\,\dd V_\gamma .
 \end{aligned}
\]
This expression is symmetric, in agreement with
\cite[Theorem 1.1]{Case}. In the defining expression the weights in
the interior add to $-4$ and those in each boundary product add to
$-3$. The corresponding volume densities cancel these weights. The
energy therefore combines a conformally invariant interior pairing with
its two boundary terms. The isolated residue pairing in
\eqref{jetmatrix} has a different domain and depends on $w$.

\subsection{A genuine operator on boundary functions}
The value of $P_3^{CQ}u$ depends on the extension of $u|_\Sigma$.
For example, take an inward distance coordinate $s$ and let
$u=s^3\chi(s)a(x')/6$. At $s=0$ all derivatives of order at most two
vanish, whereas $\eta(\Delta u)=-a$. Hence $P_3^{CQ}u=a/2$ even
though the trace is zero. To obtain an operator on boundary functions
one must select an extension.

Suppose $M$ is compact and
$\ker P_4\cap\ker B_0\cap\ker B_1=\{0\}$. Given
$\varphi\in C^\infty(\Sigma)$, use the clamped problem to define
\begin{equation}\label{DtN}
 \begin{gathered}
 P_4U_\varphi=0\quad\text{in }M,\qquad
 B_0U_\varphi=\varphi,\qquad B_1U_\varphi=0,\\
 \mathcal P_3\varphi=\tfrac12 B_3U_\varphi .
 \end{gathered}
\end{equation}
Here $B_1U_\varphi=0$ is the second boundary condition for the
fourth-order equation. We verify the complementing condition and the
normalization of the output in a single calculation.

Freeze the principal coefficients in a geodesic collar, take the
tangential Fourier transform and set $a=|\xi'|_\gamma>0$. The decaying
solutions of
$(\partial_s^2-a^2)^2V=0$ on $s\geq0$ are
$(C+Ds)e^{-as}$. Their traces are $V(0)=C$ and
$-V'(0)=aC-D$, since $\eta=-\partial_s$. Homogeneous data force
$C=D=0$, which proves the complementing condition. For unit Dirichlet
data and zero normal derivative the solution is
\[
 V(s)=(1+as)e^{-as},\qquad
 (\partial_s^2-a^2)V(s)=-2a^2e^{-as}.
\]
The term $-\overline\Delta(\eta V)$ vanishes on the boundary. The
remaining third-order term in $\tfrac12B_3$ gives
\[
 \left.\tfrac12\partial_s(\partial_s^2-a^2)V\right|_{s=0}=a^3.
\]
The elliptic boundary calculus \cite{BdM,Case} identifies this frozen
calculation with the principal symbol of the boundary map. In particular
the factor $\tfrac12$ in \eqref{DtN} makes the principal symbol exactly
$|\xi'|_\gamma^3$.

For completeness, the elliptic realization with $B_0=B_1=0$ is
self-adjoint. Indeed, the Green identity obtained by antisymmetrizing
$\mathcal E_4$ shows that the adjoint boundary conditions are the same.
For a test function with zero first two traces, $B_2$ and $B_3$ can
be varied independently by prescribing its second and third normal
derivatives successively, since the coefficients of their highest
normal derivatives are nonzero. Thus the adjoint test forces both
lower traces to vanish. Elliptic regularity and the Fredholm alternative
now give existence under the stated kernel hypothesis. Explicitly, lift
the data to any smooth $W$ with $(B_0W,B_1W)=(\varphi,0)$ and solve
$P_4Z=-P_4W$ with homogeneous data. Then $U_\varphi=W+Z$ is smooth and
unique. Positivity of the first clamped eigenvalue is unnecessary for
this inversion. If the kernel is nontrivial, solvability requires the
right-hand side to be orthogonal to it, and solutions may differ by a
kernel element. One must then address compatibility and the ambiguity
of the output before defining a boundary map.

For two solutions the Green pairing reduces to
\[
 2\int_\Sigma\varphi\,\mathcal P_3\psi\,\dd V_\gamma
   =\mathcal E_4(U_\varphi,U_\psi)
   =2\int_\Sigma\psi\,\mathcal P_3\varphi\,\dd V_\gamma .
\]
This proves formal self-adjointness. The transformation laws of
$P_4,B_0,B_1$ preserve the interior equation and both data. Uniqueness
therefore gives $\widehat U_\varphi=U_\varphi$, and \eqref{CQcov} gives
$\widehat{\mathcal P}_3\varphi=e^{-3w}\mathcal P_3\varphi$.
The nonpolynomial symbol $|\xi'|_\gamma^3$ rules out a differential
operator. On the Euclidean half-space the decaying Fourier solution
gives the multiplier $(-\overline\Delta)^{3/2}$ itself. On a general
compact filling only the principal symbol follows from that model.

The effect of the filling is explicit on the flat cylinder
$[0,L]\times T^3$. Its clamped kernel is trivial, since integrating
$U\Delta^2 U$ with both traces zero gives $\int_M(\Delta U)^2\,\dd V_g=0$,
and a harmonic function with zero trace vanishes. Take constant data
$a_0,a_L$ on the two components and impose zero normal derivatives.
Translation invariance and uniqueness reduce the equation to
$U^{(4)}=0$. Writing $t=s/L$ gives
\[
 U(s)=a_0+(a_L-a_0)(3t^2-2t^3),\qquad
 U'''(s)=-12(a_L-a_0)/L^3 .
\]
The outward normals are $-\partial_s$ and $\partial_s$ at the two
ends. Since $P_3^{CQ}U=-\tfrac12\eta(\Delta U)$ in this example,
\[
 \mathcal P_3
 \begin{pmatrix}a_0\\a_L\end{pmatrix}
  =\frac{6}{L^3}
       \begin{pmatrix}1&-1\\-1&1\end{pmatrix}
       \begin{pmatrix}a_0\\a_L\end{pmatrix}.
\]
Thus data on one component affect the output on the other. The
induced metrics of the two components are independent of $L$, while
the boundary operator varies with $L$.

There is a more specific identification for a smooth compactification
$g=\rho^2g_+$ of a Poincar\'e--Einstein metric, with $\rho$ a defining
function and $\Ric(g_+)=-3g_+$. Assume that $2$ and $0$ lie outside
the $L^2$ point spectrum of $-\Delta_{g_+}$. These numbers are
$(d^2-1)/4$ and $(d^2-9)/4$ for boundary dimension $d=3$.
Under these hypotheses \cite[Theorem 1.4]{Case} gives
$B_3U=2P_3^{\mathrm{sc}}(B_0U)$ for Paneitz-harmonic $U$, where
$P_3^{\mathrm{sc}}$ denotes the fractional GJMS operator from scattering
theory \cite{GZ}. Applying this identity to \eqref{DtN} yields
$\mathcal P_3=P_3^{\mathrm{sc}}$ for this filling.

\subsection{General even dimension}
In dimension two the corresponding map takes a boundary value to the outward normal derivative of its harmonic extension. The decaying mode $e^{-|\xi'|_\gamma s}$ gives the symbol $|\xi'|_\gamma$. For the higher-order problem let $n=2m\geq4$ be the ambient dimension and let $P_n$ be the critical
GJMS operator, with principal part $(-\Delta_g)^m$ and input weight
zero \cite{GJMS}. The constructions of Branson--Gover \cite{BG} and
Gover--Peterson \cite{GP} provide higher conformally covariant boundary
operators, including higher Robin and Chang--Qing type operators. Fix a family with the prescribed transverse orders. At the
principal level a natural scalar boundary symbol is invariant under the
orthogonal group of the tangent space of $\Sigma$. Its tangential
covariable therefore enters through $|\xi'|_\gamma^2$. Homogeneity of
degree $n-1$ leaves precisely the possible monomials
$|\xi'|_\gamma^{2j}\xi_\eta^{n-1-2j}$, $0\leq j\leq m-1$.
In differential notation the top operator has the form
\begin{equation}\label{highB}
 \begin{aligned}
 B_{n-1}u
   &=\sum_{j=0}^{m-1} b_j\overline\Delta^{\,j}
                    \nabla_\eta^{\,n-1-2j}u+R_{n-2}u,\\
 \operatorname{ord}(R_{n-2})&\leq n-2 .
 \end{aligned}
\end{equation}
Normal derivatives can be taken in a geodesic extension of $\eta$.
The lower-order terms involve the ambient curvature, $A$ and their
derivatives. In a critical covariant system the map from weight zero to
weight $1-n$ obeys
\begin{equation}
 \widehat B_{n-1}u=e^{-(n-1)\omega|_\Sigma}B_{n-1}u.
\end{equation}
The symbol argument determines the possible monomials. The choice of
operator family and normalization determines their coefficients and
the lower-order corrections. For example, even in dimension four the
trace-free part $A^\circ=A-H\gamma/3$ transforms by
$\widehat A^\circ=e^w A^\circ$. Thus
$\diver_\Sigma((A^\circ)^\sharp\overline\nabla f)$ has weight $-3$
and can be added to a top operator without changing its principal
symbol or critical covariance. Its integrated pairing is symmetric by
tangential integration by parts.

For a precise higher-order extension problem one may take the operators
$B_j=\delta_j^T$ of \cite[Section 6]{GP}. In that construction the
choice $k=m=n/2$ satisfies the even-dimensional order restriction.
Prescribe
\[
 P_nU=0,\qquad B_0U=\varphi,\qquad
 B_jU=0\quad(1\leq j\leq m-1).
\]
There are $m$ boundary conditions. Each $B_j$ has nonzero coefficient
of the pure normal derivative of order $j$, and its other terms use
lower normal derivatives. Hence homogeneous boundary conditions force
the normal jet through order $m-1$ to vanish, successively. For the
frozen principal equation the decaying solutions are
$e^{-as}\sum_{j=0}^{m-1}c_js^j$, where $a=|\xi'|_\gamma>0$.
Vanishing of those first $m$ traces forces every $c_j$ to vanish.
This verifies the complementing condition. For this family the
homogeneous problem is formally self-adjoint
\cite[Theorem 6.3]{GP}. On a compact manifold with smooth boundary,
ellipticity and triviality of its kernel thus give a unique smooth
solution for each smooth datum.

Taking the complementary trace $B_{n-1}U$ defines a boundary operator
on functions. Covariance of the interior equation and the homogeneous
auxiliary data preserves the solution under conformal rescaling, so
the output has weight $1-n$. Rescaling the normal variable by
$s\mapsto as$ in the frozen equation shows that the leading output
on unit boundary data is a constant times $a^{n-1}$. For this family the leading coefficient
is nonzero by \cite[Theorem 6.7, $\ell=0$]{GP}. We divide the
complementary trace by that coefficient, including its sign for the
chosen normal. The normalized pseudodifferential operator has principal part
\begin{equation}
 (-\overline\Delta)^{(n-1)/2}.
\end{equation}
As in the cylinder example, the principal symbol does not determine
the full operator. Establishing formal self-adjointness for another
choice of output trace would require a compatible Green pairing.
Likewise, replacing $P_n$ by $P_n^U$ on a general curved manifold
would require a comparison of the interior operators and their
boundary systems.

The residue density \eqref{alln} takes two ambient functions and has
zero unweighted boundary integral. A differential boundary operator
such as \eqref{CQ} or \eqref{highB} takes one ambient function and
uses its normal derivatives. The extension problem in \eqref{DtN}
supplies those derivatives from a boundary datum and a choice of
filling. This last step is what produces the nonlocal operator on
boundary functions.

\section{Two grouped triple-commutator residues in dimension four}\label{sec:triple}
We now compute the two expressions with exactly the indicated grouping of truncations. Put $A_j=[F,f_j]$, where $F$ acts on middle-degree forms $\Lambda^2T^*\widetilde M$, and let $f_0,f_1,f_2,f_3$ be arbitrary smooth functions. Define
\begin{align}
 \mathcal T_{1|23}&=\widetilde{\Wres}\left(
 \pi^+(f_0A_1)\,\pi^+(A_2A_3)\right),\label{triple1}\\
 \mathcal T_{12|3}&=\widetilde{\Wres}\left(
 \pi^+(f_0A_1A_2)\,\pi^+(A_3)\right).\label{triple2}
\end{align}
Here $\pi^+(T)=r^+Te^+$ denotes truncation on the base manifold.
Use $r^-,e^-$ for the complementary restriction and extension by zero.
Inserting $I=e^+r^++e^-r^-$ between two operators gives
\[
 \pi^+(P)\pi^+(Q)=\pi^+(PQ)-r^+P e^-r^-Q e^+.
\]
The second term is the singular Green contribution. For example, further
splitting the block $A_2A_3$ in \eqref{triple1} would introduce a second
such contribution. We keep both cuts as written. The projection
$\pi_z^+$ below acts on a rational symbol in the normal covariable,
while $\pi^+(T)$ acts on sections over $M$. The distinction is important
for products. The four functions may all depend on the normal coordinate.

\begin{theorem}\label{thm:triple}
For any smooth oriented four-manifold with smooth boundary and any smooth positive metric, including \eqref{lapse},
\begin{equation}\label{triplezero}
 \boxed{\mathcal T_{1|23}=0,\qquad \mathcal T_{12|3}=0.}
\end{equation}
For either cut the interior and boundary residue densities vanish
separately. The trace throughout is the ordinary fiber trace on the full
bundle of middle forms.
\end{theorem}

\noindent\textit{Proof of Theorem~\ref{thm:triple}.}
We first choose a frame that makes the grading visible in the complete
symbol. We then compute the interior term and the two boundary terms in
this frame, and finally give a trace argument on the truncated operators.

\subsection{Hodge-star grading}
Let $\Gamma=\star$ on two-forms. In four-dimensional Riemannian geometry,
\begin{equation}\label{Gamma}
 \Gamma^2=1,\qquad \Gamma F\Gamma=-F\pmod{\Psi^{-\infty}}.
\end{equation}
To prove the second identity on the closed double, recall that
$\delta=-\star\dd\star$ in dimension four and that
$\star^2=(-1)^{k(4-k)}$ on $k$-forms. For a one-form $\beta$ and a
three-form $\zeta$ these identities give
\[
 \star\dd\beta=\delta(\star\beta),\qquad
 \star\delta\zeta=-\dd(\star\zeta).
\]
Thus $\Gamma$ exchanges the exact and coexact subspaces of two-forms.
It preserves harmonic forms, since $\star$ commutes with $\Delta_H$.
On the orthogonal decomposition into these three spaces, $\dd\delta G$
and $\delta\dd G$ are the first and second orthogonal projections.
In particular the choice \eqref{F} acts by $1,-1,0$, respectively,
and the anticommutation holds exactly. A different action on the
harmonic summand alters $F$ by an operator with a smooth finite-rank
kernel. Multiplication by each $f_j$ commutes with $\Gamma$, so
$\Gamma[F,f_j]\Gamma=[\Gamma F\Gamma,f_j]$ gives
\begin{equation}\label{oddA}
 \Gamma A_j\Gamma=-A_j\pmod{\Psi^{-\infty}}.
\end{equation}

At the level of matrices the grading must be constant on a neighborhood
to permit differentiation without additional frame terms. Choose a
smooth oriented orthonormal coframe $e^1,\ldots,e^4$ of the cotangent
bundle there and put $e^{ij}=e^i\wedge e^j$. In the order
$(e^{12},e^{13},e^{14},e^{23},e^{24},e^{34})$ its matrix is
\[
 \Gamma=\begin{pmatrix}
 0&0&0&0&0&1\\0&0&0&0&-1&0\\0&0&0&1&0&0\\
 0&0&1&0&0&0\\0&-1&0&0&0&0\\1&0&0&0&0&0
 \end{pmatrix},\qquad \Gamma^2=I_6.
\]
An eigenbasis for the sign $\pm1$ consists of
\[
 \tfrac1{\sqrt2}(e^{12}\pm e^{34}),\qquad
 \tfrac1{\sqrt2}(e^{13}\mp e^{24}),\qquad
 \tfrac1{\sqrt2}(e^{14}\pm e^{23}).
\]
Use these two triples to trivialize the bundle. In an arbitrary
trivialization, writing $a=\sigma_{-1}(A_j)$,
$b=\sigma_{-2}(A_j)$, left composition would give
\[
 \sigma_{-2}(\Gamma A_j\Gamma)
   =\Gamma b\Gamma+
      \sum_\mu\Gamma(\partial_{\xi_\mu}a)D_{x_\mu}\Gamma .
\]
Here $\Gamma=\operatorname{diag}(I_3,-I_3)$ throughout the chart, so
every derivative of the matrix $\Gamma$ is zero. Equality modulo
smoothing therefore gives, degree by degree,
\begin{equation}\label{symbolodd}
 \Gamma\sigma_r(A_j)\Gamma=-\sigma_r(A_j).
\end{equation}
A grading-odd matrix has only off-diagonal blocks in this splitting,
and a grading-even matrix has only diagonal blocks. Every base or
covariable derivative of a grading-odd symbol remains grading-odd.
This statement is independent of its parity under $\xi\mapsto-\xi$.
In particular, for any three grading-odd matrices $X,Y,Z$, inserting
$\Gamma^2=I$ between adjacent factors gives
\begin{equation}\label{oddtrace}
 \tr(XYZ)=\tr(\Gamma XYZ\Gamma)=-\tr(XYZ)=0.
\end{equation}
This identity does not require the factors to commute.

The same rule is visible in the principal symbol. If
$E(\xi)=\varepsilon(\xi)\iota(\xi^\sharp)$ and $q=|\xi|^2$, then
$q^{-1}E$ projects onto the two-forms containing the $\xi$ direction.
The Hodge star interchanges this subspace with its orthogonal complement,
so $\Gamma E\Gamma=qI-E$. Thus $p=2E/q-I$ anticommutes with $\Gamma$,
as do its covariable derivatives.

\subsection{The six contributions to the interior symbol}
The interior pseudodifferential part of either grouped product is $f_0A_1A_2A_3$. Let
\[
 a_j=\sigma_{-1}(A_j),\qquad b_j=\sigma_{-2}(A_j).
\]
For $p=\sigma_0(F)$ and $h=\sigma_{-1}(F)$, formula
\eqref{commgeneral} in this frame gives
\[
 a_j=\sum_\mu p_{\xi_\mu}D_\mu f_j,\qquad
 b_j=\sum_\mu h_{\xi_\mu}D_\mu f_j+
       \tfrac12\sum_{\mu,\lambda}p_{\xi_\mu\xi_\lambda}
                                    D_\mu D_\lambda f_j .
\]
Here $D_\mu=-i\partial_{x_\mu}$. The term with $h$ includes the
dependence on the first metric derivatives and on the frame. To see
where it enters, set $C=A_1A_2$. The left-symbol product gives
\[
 C_{-2}=a_1a_2,\qquad
 C_{-3}=b_1a_2+a_1b_2+\sum_\mu(\partial_{\xi_\mu}a_1)D_\mu a_2 ,
 \qquad C_r=\sigma_r(C).
\]
The leading degree of $CA_3$ is $-3$. At degree $-4$ we can lower
the degree in either block or use one composition derivative. Thus
\[
 \sigma_{-4}(CA_3)=C_{-3}a_3+C_{-2}b_3
             +\sum_\mu(\partial_{\xi_\mu}C_{-2})D_\mu a_3 .
\]
Expanding the last derivative by the product rule, in the original
matrix order, gives
\begin{align}\label{sixterms}
 \sigma_{-4}(A_1A_2A_3)={}&b_1a_2a_3+a_1b_2a_3+a_1a_2b_3\notag\\
 &+\sum_{\mu=1}^4\left[
 (\partial_{\xi_\mu}a_1)(D_{x_\mu}a_2)a_3
 +(\partial_{\xi_\mu}a_1)a_2(D_{x_\mu}a_3)
 +a_1(\partial_{\xi_\mu}a_2)(D_{x_\mu}a_3)
 \right].
\end{align}
Every displayed summand contains exactly three odd factors by \eqref{symbolodd}. Its fiber trace is zero by \eqref{oddtrace}. Since $f_0$ multiplies on the far left, its multiplication symbol introduces no covariable derivatives and
\begin{equation}
 \tr\sigma_{-4}(f_0A_1A_2A_3)=0.
\end{equation}
This establishes pointwise vanishing before integration over the
cosphere. In particular the terms containing $h$ vanish by precisely
the same trace identity as the leading-symbol derivatives.

\subsection{The boundary order constraint}
For a product $\pi^+(P)\pi^+(Q)$ in dimension four, the boundary degree constraint is
\begin{equation}
 r+l-j-k-|\alpha|-1=-4.
\end{equation}
Write the two block orders as $-u,-v$, where $u+v=3$, and set
$r=-u-a$, $l=-v-b$ with $a,b\geq0$. Substitution gives
\[
 -(u+v)-1-(a+b+j+k+|\alpha|)=-4,\qquad
 a+b+j+k+|\alpha|=0 .
\]
All five integers vanish. This exhausts the index set, including
possible derivatives acting on $f_0$ in the first block.
For \eqref{triple1}, the block orders are $r\le-1$ and $l\le-2$. The unique allowed choice is
\begin{equation}
 (r,l,j,k,|\alpha|)=(-1,-2,0,0,0).
\end{equation}
For \eqref{triple2}, it is
\begin{equation}
 (r,l,j,k,|\alpha|)=(-2,-1,0,0,0).
\end{equation}
In the bilinear case $u+v=2$ the same count leaves one unit to
distribute. This is the source of the five cases in Section~5.
Here the coefficient in \eqref{alln} is
$(-i)^{0+0+0+1}/(0!\,1!)=-i$, and the derivative
$\partial_z^{j+1}$ on the right is still present.

\subsection{The cut \texorpdfstring{$1|23$}{1|23}}
At a boundary point, the leading block symbols are
\[
 \sigma_{-1}(f_0A_1)=f_0a_1,\qquad
 \sigma_{-2}(A_2A_3)=a_2a_3.
\]
Consequently its boundary density is exactly
\begin{equation}\label{firstboundary}
 \Psi_{1|23}=-i\rho_4 f_0\int_{|\xi'|=1}\int_{\mathbb R}
 \tr\left[(\pi_z^+a_1)\partial_z(a_2a_3)\right]
 \dd z\,\sigma(\xi')\dd x'.
\end{equation}
The projection acts only on the normal covariable, so it preserves the constant-matrix grading. Hence $\pi_z^+a_1$ is odd, whereas
\[
 \partial_z(a_2a_3)=(\partial_za_2)a_3+a_2(\partial_za_3)
\]
is even. Each trace in \eqref{firstboundary} is therefore zero before either covariable integration. Thus $\Psi_{1|23}=0$ pointwise. This proof does not need the parity-removal lemma or an integration-by-parts cancellation between different boundary terms.

\subsection{The cut \texorpdfstring{$12|3$}{12|3}}
Now
\[
 \sigma_{-2}(f_0A_1A_2)=f_0a_1a_2,\qquad
 \sigma_{-1}(A_3)=a_3,
\]
and the boundary density is
\begin{equation}\label{secondboundary}
 \Psi_{12|3}=-i\rho_4 f_0\int_{|\xi'|=1}\int_{\mathbb R}
 \tr\left[\pi_z^+(a_1a_2)\partial_za_3\right]
 \dd z\,\sigma(\xi')\dd x'.
\end{equation}
Projection of the full matrix $a_1a_2$ is essential. For example,
our convention gives
\[
 \pi_z^+\!\left(\frac{1}{(z-i)(z+i)}\right)
   =\frac{1}{2i(z-i)},\qquad
 \left(\pi_z^+\frac1{z-i}\right)
 \left(\pi_z^+\frac1{z+i}\right)=0.
\]
Nevertheless the grading commutes with the projection since it is
represented by a constant matrix. Thus $\pi_z^+(a_1a_2)$ is even and
$\partial_za_3$ is odd. Their product is off diagonal, so the trace
in \eqref{secondboundary} vanishes at each covariable.

To make the function derivatives explicit, write
$p_\mu=\partial_{\xi_\mu}p$ and $p_{\mu n}=\partial_zp_\mu$.
Each of the three leading commutators contributes $-i$ and the
boundary coefficient contributes a fourth $-i$. Since $(-i)^4=1$,
the two densities are
\begin{align}
 \Psi_{1|23}={}&\rho_4 f_0\sum_{\mu,\lambda,\kappa}
 (\partial_\mu f_1)(\partial_\lambda f_2)(\partial_\kappa f_3)
 \int\tr\left[(\pi_z^+p_\mu)
 (p_{\lambda n}p_\kappa+p_\lambda p_{\kappa n})\right]\dd z\,\sigma(\xi')\dd x',\label{tripleprincipal1}\\
 \Psi_{12|3}={}&\rho_4 f_0\sum_{\mu,\lambda,\kappa}
 (\partial_\mu f_1)(\partial_\lambda f_2)(\partial_\kappa f_3)
 \int\tr\left[\pi_z^+(p_\mu p_\lambda)p_{\kappa n}\right]\dd z\,\sigma(\xi')\dd x'.\label{tripleprincipal2}
\end{align}
Each integral is over $S^2\times\mathbb R$, and $n=4$ denotes the normal index. Every $p_\mu$ and $p_{\mu n}$ is grading-odd. Hence the three-factor traces vanish separately. These formulas explicitly cover normal derivatives of the test functions, and show that no curvature or second-fundamental-form term survives in either boundary density.

\subsection{The residue trace and localization}
Let $\Gamma_+$ be multiplication by the Hodge-star endomorphism on $M$. Multiplication commutes with restriction and extension by zero, giving
\begin{equation}
 \Gamma_+\pi^+(T)\Gamma_+=\pi^+(\Gamma T\Gamma)
\end{equation}
Indeed, $\Gamma_+r^+=r^+\Gamma$ and $e^+\Gamma_+=\Gamma e^+$.
If $\mathcal Q=P_+Q_+$ is either product, then
\[
 \Gamma_+\mathcal Q\Gamma_+
 =(\Gamma_+P_+\Gamma_+)(\Gamma_+Q_+\Gamma_+).
\]
Exactly one of the two factors changes sign, giving
\[
 \Gamma_+\mathcal Q\Gamma_+=-\mathcal Q
 \pmod{\text{residue-zero smoothing terms}}.
\]
By the trace property and $\Gamma_+^2=1$,
\begin{equation}
 \widetilde{\Wres}(\mathcal Q)
 =\widetilde{\Wres}(\Gamma_+\mathcal Q\Gamma_+)
 =-\widetilde{\Wres}(\mathcal Q)=0.
\end{equation}
For the first equality cyclicity moves the leftmost $\Gamma_+$ to
the right, where $\Gamma_+^2=I$. The argument uses only multiplication
and truncation and allows arbitrary $f_0$. Testing first with $f_0$
supported in the interior forces the interior density to vanish. The
order count showed that the boundary term uses only $f_0|_\Sigma$.
Every smooth boundary function occurs as such a trace, so localization
forces that density to vanish as well. The preceding symbol calculation
establishes the stronger cancellation of the individual fiber traces.
Both cuts therefore vanish for arbitrary lapse and tangential metric,
without any integration by parts between the two cuts. \hfill$\square$

\section{Two quartic conformal pairs and their six-dimensional calculation}\label{sec:quartic}
The vanishing argument of Section~\ref{sec:triple} depends on the odd number of commutators. Four commutators give a different problem. In this section $n=2m\geq6$, $F$ acts on all complex middle forms, and $A_j=[F,f_j]$. Fix the same collar convention as in Theorem~\ref{thm:extension}. Initially $f_0$ is constant in the collar direction near $\Sigma$; the other four functions are unrestricted. Define
\begin{align}
 \mathcal Q_{1|234}(f_0;\mathbf f)
 &=\widetilde{\Wres}\bigl(\pi^+(f_0A_1)\pi^+(A_2A_3A_4)\bigr),\label{quartic13}\\
 \mathcal Q_{12|34}(f_0;\mathbf f)
 &=\widetilde{\Wres}\bigl(\pi^+(f_0A_1A_2)\pi^+(A_3A_4)\bigr),\label{quartic22}
\end{align}
where $\mathbf f=(f_1,f_2,f_3,f_4)$. The products inside each truncation are composed on the double. No truncation is distributed over a product.

\subsection{Construction in every even dimension at least six}
\begin{theorem}[Quartic general-collar conformal pairs]\label{thm:quarticpairs}
For every smooth positive collar metric, there are unique local four-linear density pairs
\begin{equation}\label{quarticpairs}
 (\Theta_n,\Theta_{n-1}^{1|234}),\qquad
 (\Theta_n,\Theta_{n-1}^{12|34})
\end{equation}
such that, for $\lambda=1|234,12|34$,
\begin{equation}\label{quarticdecomp}
 \mathcal Q_\lambda(f_0;\mathbf f)
 =\int_M f_0\Theta_n(\mathbf f)
  +\int_\Sigma f_0|_\Sigma\Theta_{n-1}^\lambda(\mathbf f).
\end{equation}
Here the interior representative is fixed by
\begin{equation}\label{quarticintdef}
 \Theta_n=\rho_n\int_{|\xi|=1}
 \tr\sigma_{-n}(A_1A_2A_3A_4)\,\sigma(\xi)\dd x.
\end{equation}
Both pairs are independent of smooth extensions to the double and conformally invariant as densities, with the collar convention fixed. They vanish if any one of $f_1,\ldots,f_4$ is constant. Their scalar representatives have conformal weights $-n$ and $-(n-1)$, respectively. The interior member is shared by the two pairs; equality of their boundary members is not asserted.
\end{theorem}
\begin{proof}
For the first cut let $(P,Q)=(A_1,A_2A_3A_4)$, and for the second
let $(P,Q)=(A_1A_2,A_3A_4)$. The differential construction and
parametrix of Section~2 give the transmission property, which is
preserved by commutators with functions and by composition. In the
boundary calculus,
\[
 (f_0P)_+ Q_+=(f_0PQ)_+ +G_\lambda,\qquad
 G_\lambda=-r^+f_0P e^-r^-Qe^+ .
\]
Both products $PQ$ equal $A_1A_2A_3A_4$. Left multiplication has no
covariable derivatives, hence
$\sigma_{-n}(f_0PQ)=f_0\sigma_{-n}(PQ)$ exactly. The interior
contribution of the residue trace is therefore \eqref{quarticintdef}
for either cut. The normal trace of $G_\lambda$ is determined by the
two separate blocks. In its symbol formula all left base derivatives
are normal, and the chosen extension of $f_0$ has zero positive
normal derivatives. Consequently the boundary term also factors
through $f_0|_\Sigma$, giving \eqref{quarticdecomp}.

The order conditions in the interior composition and the boundary
normal trace select finitely many derivatives. The recursion in
Section~3 determines them from the jets on the given side of the
double. Any two extensions have these jets in common, even though
their global harmonic projections may differ. This proves locality
and extension independence. Multilinearity follows directly from
linearity of $f\mapsto[F,f]$ in its argument.

For uniqueness, subtract two decompositions and choose
$f_0\in C_c^\infty(M^\circ)$. The difference of the interior densities
pairs to zero with every such test function and hence vanishes. It
extends smoothly to the boundary. For any $\varphi\in C^\infty(\Sigma)$
take $f_0(x',s)=\chi(s)\varphi(x')$ in the fixed collar, with
$\chi=1$ near zero and supported in that collar. The remaining identity
then tests the difference of boundary densities against every $\varphi$.
This gives pointwise equality on $\Sigma$.

On $m$-forms the conformal factors in the $L^2$ inner product cancel
because $n=2m$. The exact subspace is unchanged, so \eqref{Fcov}
applies. Substituting the rescaled commutators one at a time changes
each composition by terms with a smoothing factor. They have zero
residue. The same two classes of test multipliers identify the
interior and boundary densities separately for the two metrics.
Writing them as scalars times $\dd V_g$ and $\dd V_\gamma$ gives
weights $-n$ and $1-n$, since the volume factors are $e^{n\omega}$
and $e^{(n-1)\omega}$. Finally any constant argument yields a zero
commutator. This proves every assertion for each fixed ordering
and cut.
\end{proof}

On complex middle forms $\star^2=(-1)^m$, so $\Gamma=i^m\star$ is
an involution. It exchanges the two Hodge summands in the proof of
Theorem~\ref{thm:triple}. The four minus signs from the commutators
now multiply to $+1$. Thus the fourfold product preserves the
eigenspaces of $\Gamma$, and its diagonal blocks can have nonzero
trace. Moreover, the trace property permits cyclic permutation of
whole factors of the boundary algebra. It gives no general rule
for moving a commutator through a truncation.

For an explicit formula in general dimension, use the two choices of
$P,Q$ from the proof, with respective orders bounded by $-u,-v$.
Here $(u,v)=(1,3)$ or $(2,2)$. Write $P_r=\sigma_r(P)$,
$Q_l=\sigma_l(Q)$ and $P_r^+=\pi_z^+P_r$. The normal trace in the
boundary residue formula gives
\begin{align}\label{quarticalln}
 \Theta_{n-1}^{P|Q}
 ={}&\rho_n\sum_{\substack{r\leq-u,\ l\leq-v,\ j,k\geq0\\
 \alpha\in\mathbb N^{n-1},\ r+l-j-k-|\alpha|-1=-n}}
 \frac{(-i)^{|\alpha|+j+k+1}}{\alpha!(j+k+1)!}\notag\\
 &\quad\cdot\int_{S^{n-2}}\int_{\mathbb R}
 \tr\left[(\partial_s^j\partial_{\xi'}^\alpha\partial_z^k P_r^+)
 (\partial_{x'}^\alpha\partial_z^{j+1}\partial_s^k Q_l)\right]
 \dd z\,\dd S\,\dd x'.
\end{align}
Put $r=-u-a$ and $l=-v-b$. Since $u+v=4$, the order condition
reads $-5-(a+b+j+k+|\alpha|)=-n$. Equivalently,
\begin{equation}\label{quarticdeficit}
 a+b+j+k+|\alpha|=n-5.
\end{equation}
Each summation variable is nonnegative. There is no boundary term
of this kind in dimension four, and in dimension six exactly one of
the five quantities is one. All block coefficients follow from
\eqref{inverse}--\eqref{psymbol} by composition.

To check the Hardy reduction for these larger blocks, let $U_r,V_l$
be two homogeneous symbols with the parity of their respective
degrees. A term $(\partial_\xi^\beta U_r)D_x^\beta V_l$ has degree
$r+l-|\beta|$ and sign $(-1)^{r+l-|\beta|}$ on reflection. Induction
therefore gives the same parity for each block. Including the displayed
derivatives in \eqref{quarticalln}, the product of the two signs is
\[
 (-1)^{r-|\alpha|-k}\,(-1)^{l-j-1}=(-1)^{-n}=1 .
\]
Simultaneous reflection of $\xi'$ and $z$ interchanges the two pole
parts of the first factor and preserves the integrated trace.
Lemma~\ref{lem:half} thus replaces each projected integral by half its
unprojected value. The equality holds after integration. The averaging
in Theorem~\ref{thm:divergence} additionally used symmetry of the
bilinear density. Such an exchange would alter the prescribed ordered
blocks in the present problem.

\subsection{Six-dimensional metric and commutator symbols}
In six dimensions the four commutators have total leading order $-4$.
The interior calculation can lower this by two, and the boundary
calculation by one in addition to its required normal covariable
derivative. Thus we shall need precisely the first three homogeneous
terms of each commutator for the interior and the first two for the
boundary.

Work in the coordinate exterior-algebra frame. Let $\varepsilon^i$ mean wedge multiplication by $\dd x^i$ and $I_i$ contraction by $\partial_i$. These are constant matrices on $\Lambda^*\mathbb C^6$, determined by
\begin{equation}
 \varepsilon^i\varepsilon^j+\varepsilon^j\varepsilon^i=0,
 \quad I_iI_j+I_jI_i=0,
 \quad I_i\varepsilon^j+\varepsilon^jI_i=\delta_i^j.
\end{equation}
All degree-preserving expressions below are restricted to $\Lambda^3$, of dimension $20$, before taking the ordinary trace. Put
\begin{align}
 \Gamma^k_{ij}&=\tfrac12g^{k\ell}
 (\partial_i g_{j\ell}+\partial_jg_{i\ell}-\partial_\ell g_{ij}),
 &W_j&=-\Gamma^k_{j\ell}\varepsilon^\ell I_k,\notag\\
 e&=i\varepsilon^j\xi_j,
 &b&=-i g^{ij}I_i\xi_j,
 &c&=-g^{ij}I_iW_j.\label{quarticmetricmat}
\end{align}
Indeed, on $\dd x^{i_1}\wedge\cdots\wedge\dd x^{i_r}$ the operator
$\varepsilon^\ell I_k$ replaces, in turn, each occurrence of $\dd x^k$
by $\dd x^\ell$. The two signs from removing and reinserting that
factor cancel. Since $\nabla_j\dd x^k=-\Gamma^k_{j\ell}\dd x^\ell$,
the connection on forms is $\nabla_j=\partial_j+W_j$. The symmetry
$\Gamma^k_{j\ell}=\Gamma^k_{\ell j}$ gives
$\varepsilon^jW_j=0$, so $\dd=\varepsilon^j\partial_j$ and
$\delta=-g^{ij}I_i(\partial_j+W_j)$ have symbols $e$ and $b+c$.

Use the left product $U\#V=\sum_\beta
(\partial_\xi^\beta U)D_x^\beta V/\beta!$ at the degrees under
consideration. The polynomial $e$ is linear in $\xi$ and independent
of $x$. As $\partial_{\xi_j}e=i\varepsilon^j$, the two products are
\[
 e\#(b+c)=eb+ec+\varepsilon^j\partial_j b+
                 \varepsilon^j\partial_j c,\qquad
 (b+c)\#e=be+ce .
\]
The exterior-algebra anticommutator gives $eb+be=|\xi|_g^2 I$.
Adding and subtracting the two products, and collecting degrees,
gives the symbols of $\Delta_H$ and of $\dd\delta-\delta\dd$,
respectively,
\begin{align}
 L_2&=eb+be=|\xi|_g^2I,&
 C_2&=eb-be,\notag\\
 L_1&=ec+ce+\varepsilon^j\partial_j b,&
 C_1&=ec-ce+\varepsilon^j\partial_j b,\notag\\
 L_0&=\varepsilon^j\partial_j c,&
 C_0&=\varepsilon^j\partial_j c.\label{quarticLC}
\end{align}

Write $q=|\xi|_g^2$, $D_i=-i\partial_i$, and denote the term of
degree $-r$ in the inverse by $V_r$. Define the first two composition
corrections by
\[
 J(U,V)=\sum_i U_{\xi_i}D_iV,\qquad
 J_2(U,V)=\tfrac12\sum_{i,j} U_{\xi_i\xi_j}D_iD_jV .
\]
The factor $1/2$ accounts for equal indices and for the two occurrences
of each mixed derivative. Since $\Delta_H G=I$ modulo a smooth
projection, the degrees $0,-1,-2$ of $L\# V$ satisfy
\[
 \begin{aligned}
 qV_2&=I,\\
 qV_3+L_1V_2+J(qI,V_2)&=0,\\
 qV_4+L_1V_3+L_0V_2+J(qI,V_3)+J(L_1,V_2)+J_2(qI,V_2)&=0.
 \end{aligned}
\]
The principal coefficient is scalar, so solving these equations
successively gives
\begin{align}
 V_2={}&q^{-1}I,\notag\\
 V_3={}&-q^{-1}\left(L_1V_2+\sum_i q_{\xi_i}D_iV_2\right),\notag\\
 V_4={}&-q^{-1}\left[L_1V_3+L_0V_2
 +\sum_i\big(q_{\xi_i}D_iV_3+(L_1)_{\xi_i}D_iV_2\big)
 +\frac12\sum_{i,j}q_{\xi_i\xi_j}D_iD_jV_2\right].\label{quarticV}
\end{align}
The same three equations for $C\# V$ now compute the symbol of $F$.
The degrees $0,-1,-2$ are denoted by $p,h,k$ in this section. Keeping
the order of the matrices yields
\begin{align}
 p={}&C_2V_2,\notag\\
 h={}&C_2V_3+C_1V_2+\sum_i(C_2)_{\xi_i}D_iV_2,\notag\\
 k={}&C_2V_4+C_1V_3+C_0V_2
 +\sum_i\big((C_2)_{\xi_i}D_iV_3+(C_1)_{\xi_i}D_iV_2\big)
 +\frac12\sum_{i,j}(C_2)_{\xi_i\xi_j}D_iD_jV_2.\label{quarticphk}
\end{align}
For scalar $f$ the terms of derivative order zero cancel in
$\sigma(F)\#f-f\#\sigma(F)$. A term with $r$ derivatives and a
coefficient of degree $-d$ in $F$ has degree $-r-d$. For degree
$-3$ the possibilities are $(r,d)=(1,2),(2,1),(3,0)$.
Writing the multi-index sums as ordered sums and using
$(-i)^2/2!=-1/2$ and $(-i)^3/3!=i/6$ gives, in degrees $-1,-2,-3$,
\begin{align}
 a_j&=-i\sum_\mu p_{\xi_\mu}\partial_\mu f_j,\notag\\
 b_j&=-i\sum_\mu h_{\xi_\mu}\partial_\mu f_j
       -\frac12\sum_{\mu,\nu}p_{\xi_\mu\xi_\nu}\partial_\mu\partial_\nu f_j,\notag\\
 c_j&=-i\sum_\mu k_{\xi_\mu}\partial_\mu f_j
       -\frac12\sum_{\mu,\nu}h_{\xi_\mu\xi_\nu}\partial_\mu\partial_\nu f_j
       +\frac{i}{6}\sum_{\mu,\nu,\lambda}
       p_{\xi_\mu\xi_\nu\xi_\lambda}
       \partial_\mu\partial_\nu\partial_\lambda f_j.\label{quarticabc}
\end{align}
Here the subscript $j$ identifies the function. The symbols $h,k$
respectively use at most one and two derivatives of the metric.
Even at a point where all first derivatives of $g$ vanish, the
derivative of a symbol containing those first derivatives can be
nonzero. For instance, at such a point
\[
 D_i V_2=0,\qquad
 D_iD_j V_2=q^{-2}(\partial_i\partial_j q)I .
\]
This follows by differentiating $q^{-1}$ twice before evaluation.
Imposing normal coordinates on the undifferentiated expressions
would lose the second term in this display.

\subsection{The complete interior coefficient of degree minus six}
Use independent copies $(x^{(j)},\xi^{(j)})$ for the four factors and retain their written matrix order. Define
\begin{equation}
 \mathcal E=\sum_{1\leq r<s\leq4}\sum_{\mu=1}^6
 \partial_{\xi^{(r)}_\mu}\partial_{x^{(s)}_\mu}.
\end{equation}
Write $E_{rs}$ for the summand with fixed $r<s$ and the sum over
$\mu$ understood. The symbol of an ordered product is obtained by
applying $\exp(-i\mathcal E)$ to the product in independent variables
and then restricting to the diagonal. To see this, begin with the
ordinary two-factor formula. When a new factor is appended on the
right, a covariable derivative on the previously restricted product
is the sum of the derivatives on its earlier factors. Thus the
additional exponent for a new factor $s$ is
$-i\sum_{r<s}E_{rs}$. These constant-coefficient differential
operators commute with one another, while the matrix factors remain
in their original order. Induction gives the stated formula at every
finite degree.

Let $Z_0=a_1a_2a_3a_4$, let $Z_1$ be the sum of the four ordered products obtained by replacing one $a_j$ by $b_j$, and let
\begin{equation}\label{quarticZ2}
 Z_2=\sum_{j=1}^4 a_1\cdots c_j\cdots a_4
 +\sum_{1\leq j<k\leq4}a_1\cdots b_j\cdots b_k\cdots a_4.
\end{equation}
All omitted factors in $Z_2$ are $a$'s in their original positions.
A substitution $a\mapsto b$ costs one order and $a\mapsto c$ costs
two. Each $E_{rs}$ also costs one order. The only ways to obtain a
total drop of two are therefore $Z_2$ without differentiation,
$Z_1$ with one derivative pair, and $Z_0$ with two pairs. Expanding
the exponential to second order gives
\begin{equation}\label{quarticK6}
 \boxed{K_6=\left[Z_2-i\mathcal E Z_1
                       -\tfrac12\mathcal E^2 Z_0\right]_{x^{(j)}=x,\,\xi^{(j)}=\xi}.}
\end{equation}
For example, two of the terms before restriction to the diagonal are
\[
 \begin{aligned}
 E_{13}(a_1 b_2 a_3 a_4)
   &=\sum_\mu (\partial_{\xi_\mu}a_1)b_2(\partial_{x_\mu}a_3)a_4,\\
 E_{12}E_{23}Z_0
   &=\sum_{\mu,\nu}(\partial_{\xi_\mu}a_1)
     (\partial_{x_\mu}\partial_{\xi_\nu}a_2)
     (\partial_{x_\nu}a_3)a_4 .
 \end{aligned}
\]
The second example differentiates one symbol in both variables. For
distinct pairs the two possible orders in $\mathcal E^2$ cancel
the factor $1/2$ in magnitude, while for a repeated pair the factor
remains. There are four choices for one $c$, six for two $b$'s,
$4\cdot6$ choices of one $b$ and one pair, and
$6+\binom62=21$ unordered pairs with repetition. The sum is
$4+6+24+21=55$ types before the coordinate indices are summed.

Here is a completely evaluated integration rule. At the point in question choose $g_{ij}=\delta_{ij}$. For a finite rational sum whose denominators are powers of $q=\sum\xi_i^2$, define the linear functional $\mathsf S_6$ by
\begin{equation}\label{quarticS}
 \mathsf S_6\left(\frac{\xi^\beta}{q^r}\right)
 =\begin{cases}
 \displaystyle\frac{2\prod_{i=1}^6\Gamma(\alpha_i+\tfrac12)}
 {\Gamma(|\alpha|+3)},&\beta=2\alpha,\\[6pt]
 0,&\text{some $\beta_i$ is odd}.
 \end{cases}
\end{equation}
To derive this rule, an odd exponent gives zero by reflection.
For even exponents the product of one-dimensional Gaussian integrals
and the radial decomposition in six variables give the same quantity,
\[
 \prod_{i=1}^6\Gamma(\alpha_i+\tfrac12)
 =\int_{\mathbb R^6}e^{-|\xi|^2}\xi^{2\alpha}\,\dd\xi
 =\tfrac12\Gamma(|\alpha|+3)\int_{S^5}\xi^{2\alpha}\,\dd S.
\]
The radial factor follows from $t=|\xi|^2$. On the sphere $q=1$,
which explains the independence of the denominator exponent in
\eqref{quarticS}. All remaining expressions are rational in $\xi$
with denominators that are powers of $q$. In particular
$\mathsf S_6(1)=\pi^3$, so this functional integrates with the full
surface measure. Restoring the metric density gives
\begin{equation}\label{quarticinterioranswer}
 \boxed{\Theta_6=\rho_6\mathsf S_6(\tr K_6)\,\dd V_g.}
\end{equation}
All gamma factors in \eqref{quarticS} have integer or half-integer arguments. Thus this is a finite formula with rational multiples of $\pi^3$ as numerical coefficients and with no unevaluated covariable integral or unknown homogeneous symbol.

\subsection{The two sets of boundary block matrices}
Use a geodesic collar $g=\dd s^2+\gamma_s$ and tangential normal coordinates at a boundary point. Write $z=\xi_6$, and retain the full coordinate exterior-algebra trivialization used above. For any two matrices define the first composition correction
\begin{equation}
 J(U,V)=\sum_{\mu=1}^6(\partial_{\xi_\mu}U)D_\mu V.
\end{equation}
To obtain the two leading coefficients of a product, use the
leading symbols in every factor, and then either replace one factor
by its next symbol or apply one $J$ correction. For $1|234$ this gives
\begin{align}
 P&=a_1,& P'&=b_1,\notag\\
 Q&=a_2a_3a_4,\notag\\
 Q'&=b_2a_3a_4+a_2b_3a_4+a_2a_3b_4
       +J(a_2,a_3)a_4+J(a_2a_3,a_4).\label{quarticblocks13}
\end{align}
In particular,
\[
 J(a_2a_3,a_4)=
 \sum_\mu\big[(\partial_{\xi_\mu}a_2)a_3+
                a_2(\partial_{\xi_\mu}a_3)\big]D_\mu a_4 .
\]
The derivative in this expression accounts for the pairs $(2,4)$ and
$(3,4)$, while $J(a_2,a_3)a_4$ accounts for $(2,3)$. There is no
pair crossing the cut inside a block coefficient. The interaction of
the two blocks occurs through the boundary trace. For $12|34$ the
same product rule applied to each two-factor block gives
\begin{align}
 P&=a_1a_2,& P'&=b_1a_2+a_1b_2+J(a_1,a_2),\notag\\
 Q&=a_3a_4,& Q'&=b_3a_4+a_3b_4+J(a_3,a_4).\label{quarticblocks22}
\end{align}
The primes in these two displays denote the next order, not differentiation. In particular $Q'$ in \eqref{quarticblocks13} includes all three first-order composition edges. All metric first jets in $h$, $D_\mu a_j$, and normal derivatives of the leading symbols remain present.

\subsection{All five boundary cases and their exact integration}
For $n=6$, \eqref{quarticdeficit} is $a+b+j+k+|\alpha|=1$. Thus the complete list is
\begin{center}
\renewcommand{\arraystretch}{1.18}
\begin{tabular}{c|ccccc|cc}
 & & & & & & \multicolumn{2}{c}{Coefficient}\\
 Case&$a$&$b$&$j$&$k$&$|\alpha|$& projected & full integral\\\hline
 I   &0&0&0&0&1&$-1$&$-1/2$\\
 II  &0&0&1&0&0&$-1/2$&$-1/4$\\
 III &0&0&0&1&0&$-1/2$&$-1/4$\\
 IV  &1&0&0&0&0&$-i$&$-i/2$\\
 V   &0&1&0&0&0&$-i$&$-i/2$
\end{tabular}
\end{center}
In case I, $\alpha$ is a tangential unit multi-index and
$(-i)^2/(\alpha!\,1!)=-1$. In cases II and III the numerator is
again $(-i)^2$, but $(j+k+1)!=2$. In cases IV and V the extra order
comes from $P'$ or $Q'$, so only the compulsory $\partial_z$ on the
right remains. The last column includes the factor $1/2$ proved above.
With $a$ used below as a tangential index, the sum of the five full
integrands is
\begin{align}\label{quarticBkernel}
 K_5(P,Q)={}&-\frac12\sum_{a=1}^5
        (\partial_{\xi_a}P)(\partial_a\partial_z Q)
 -\frac14(\partial_s P)(\partial_z^2Q)
 -\frac14(\partial_zP)(\partial_z\partial_sQ)\notag\\
 &-\frac{i}{2}\bigl(P'\partial_zQ+P\partial_z Q'\bigr).
\end{align}
The four blocks in \eqref{quarticBkernel} are precisely \eqref{quarticblocks13} or \eqref{quarticblocks22}. The first line contains cases I--III, and the second cases IV--V. No symmetry between these unequal, ordered blocks is used to discard a term.

At the chosen point $q=|\xi'|^2+z^2$. Define the second exact moment functional by
\begin{equation}\label{quarticC}
 \mathsf C_6\left(\frac{(\xi')^{2\alpha}z^{2b}}{q^r}\right)
 =\frac{2\prod_{a=1}^5\Gamma(\alpha_a+\tfrac12)}
        {\Gamma(|\alpha|+\tfrac52)}
  \frac{\Gamma(b+\tfrac12)\Gamma(r-b-\tfrac12)}{\Gamma(r)}.
\end{equation}
Each odd monomial integrates to zero by reflection. For the even
monomials, first integrate $(\xi')^{2\alpha}$ over $S^4$ by the same
Gaussian argument as before. The result is the first gamma quotient.
On this cylinder $q=1+z^2$, and setting $u=z^2$ on the positive
half-line gives the second quotient,
\[
 \begin{aligned}
 \int_{\mathbb R}\frac{z^{2b}}{(1+z^2)^r}\,\dd z
 &=\int_0^\infty\frac{u^{b-1/2}}{(1+u)^r}\,\dd u\\
 &=\mathrm B(b+\tfrac12,r-b-\tfrac12)
 =\frac{\Gamma(b+\tfrac12)\Gamma(r-b-\tfrac12)}{\Gamma(r)} .
 \end{aligned}
\]
Homogeneity $-6$ gives $r=|\alpha|+b+3$, so the integral converges
at both ends. Linearity and equality with the integral imply that any
two expansions of the same rational function have the same value.
Consequently the two ordered boundary densities are
\begin{align}
 \boxed{\Theta_5^{1|234}
 =\rho_6\mathsf C_6\bigl(\tr K_5(P,Q)\bigr)\dd V_\gamma,
 \quad(P,P',Q,Q')\text{ from \eqref{quarticblocks13}},}\label{quarticanswer13}\\
 \boxed{\Theta_5^{12|34}
 =\rho_6\mathsf C_6\bigl(\tr K_5(P,Q)\bigr)\dd V_\gamma,
 \quad(P,P',Q,Q')\text{ from \eqref{quarticblocks22}}.}\label{quarticanswer22}
\end{align}
Every monomial in the boundary integrand has homogeneity $-6$. For an even monomial this means $r=|\alpha|+b+3$, so the factor $\Gamma(r-b-1/2)$ in \eqref{quarticC} cancels the angular denominator. Consequently
\begin{equation}\label{quarticcylinderidentity}
 \mathsf C_6(H)=\mathsf S_6(H)\qquad\text{for homogeneous rational $H$ of degree $-6$}.
\end{equation}
Geometrically, set $\Phi(\theta,z)=(\theta,z)/\sqrt{1+z^2}$.
Four orthonormal tangential directions on $S^4$ have length
$(1+z^2)^{-1/2}$ under $\dd\Phi$, and the orthogonal $z$ direction
has length $(1+z^2)^{-1}$. The product gives the area factor
$(1+z^2)^{-3}$. It cancels the factor $(1+z^2)^3$ from evaluating
a homogeneous function of degree $-6$ at $\Phi(\theta,z)$.
Only the two poles are missed, a set of zero measure. This proves
\eqref{quarticcylinderidentity} directly and will allow us to
evaluate the same coefficients in two ways.

\subsection{Geometric interpretation and use for a general lapse}
The formulas can be evaluated intrinsically from geometric jets. For the interior use Riemannian normal coordinates, with curvature convention fixed by
\begin{equation}
 g_{ij,k}=0,\qquad
 g_{ij,k\ell}=-\tfrac13(R_{ikj\ell}+R_{i\ell jk}).\label{quarticnormalbulk}
\end{equation}
For a radial geodesic $\exp_x(tv)$, ordinary differentiation of
$f(\exp_x(tv))$ at $t=0$ gives the coordinate derivatives contracted
with repeated copies of $v$. Covariant differentiation along the
geodesic gives the same values because the velocity is parallel.
Polarizing in $v$ identifies the first three coordinate derivatives
with $\dd f,\nabla^2 f,\nabla^{(3)}f$, where the last tensor is
completely symmetrized. Each function needs at least one derivative.
The two remaining derivatives of total weight six can fall on one
function, on two distinct functions, or on the metric. Terms with
one derivative on the metric vanish in these coordinates. Equation
\eqref{quarticnormalbulk} converts the second metric derivatives into
curvature, leaving exactly the types
\begin{equation}\label{quarticgeomtypes}
 \nabla^{(3)}f_j\otimes\!\bigotimes_{k\ne j}df_k,\qquad
 \nabla^2f_j\otimes\nabla^2f_k\otimes df_\ell\otimes df_r,\qquad
 R\otimes df_1\otimes df_2\otimes df_3\otimes df_4.
\end{equation}
The labels of the four functions remain ordered. Formula~\eqref{quarticS} fixes the coefficient of each contraction; \eqref{quarticgeomtypes} alone would not do so.

At the boundary choose an inward geodesic variable $s$ and normal
coordinates for $\gamma_0$ at the boundary point. Then
$g_{66}=1$, $g_{6a}=0$ throughout the chart. Write
$L_{ab}=\frac12\partial_s\gamma_{ab}$ and $\nu=\partial_s$.
The Christoffel formula gives
$\Gamma^6_{ab}=-\frac12\partial_s\gamma_{ab}$ and
$\Gamma^b_{a6}=\frac12\gamma^{bc}\partial_s\gamma_{ac}$.
Solving $(\nabla^2f)_{ij}=\partial_i\partial_j f-
\Gamma^k_{ij}\partial_k f$ for the coordinate derivatives then gives
\begin{align}
 &g_{ij}=\delta_{ij},\qquad g_{ij,a}=0\quad(a<6),
 \qquad g_{ab,6}=2L_{ab},\notag\\
 &\Gamma^6_{ab}=-L_{ab},\qquad
 \Gamma^b_{a6}=L_a{}^b,\qquad
 \Gamma^k_{66}=0,\label{quarticnormalboundary}\\
 &\partial_a\partial_b f_j=(\nabla^2f_j)_{ab}-L_{ab}\nu f_j,
 \qquad
 \partial_a\partial_6 f_j=(\nabla^2f_j)_{a6}+L_a{}^b\partial_bf_j,
 \qquad
 \partial_6^2f_j=(\nabla^2f_j)_{66}.\notag
\end{align}
All other tangential Christoffel coefficients vanish at this point. Substitute these identities after the differentiations in \eqref{quarticBkernel}. The result is a universal contraction, using $\gamma$ and $\nu$, of
\begin{equation}\label{quarticboundarytypes}
 \nabla^2f_j\otimes\!\bigotimes_{k\ne j}df_k,\qquad
 L\otimes df_1\otimes df_2\otimes df_3\otimes df_4.
\end{equation}
Indeed, the four first derivatives of the functions leave one unit
of weight. It is supplied by one additional function derivative or by
a first metric derivative. A curvature tensor or derivative of $L$
would require two. The anisotropic part of $L$ is retained throughout.
These formulas determine the coefficients by finite matrix operations
and the displayed moments. We keep this representation for general
jets and expand individual contractions for the families below.

For the lapse metric of \eqref{lapse} the geometric input is
\begin{equation}\label{quarticlapse}
 g=N^2\dd t^2+\gamma_t,\qquad
 \nu=N^{-1}\partial_t,\qquad
 L_{ab}=\frac{1}{2N}\partial_t\gamma_{ab},\qquad
 (\nabla^2f)_{ij}=\partial_i\partial_j f-\Gamma^k_{ij}\partial_k f .
\end{equation}
Indeed $g^{tt}=N^{-2}$, $g^{ta}=0$ and $g^{ab}=\gamma^{ab}$. Writing
$\dot\gamma=\partial_t\gamma$, the Christoffel formula gives
\[
 \begin{aligned}
 \Gamma^c_{ab}&=\Gamma^c_{ab}(\gamma_t),&
 \Gamma^t_{ab}&=-\dot\gamma_{ab}/(2N^2),&
 \Gamma^b_{at}&=\tfrac12\gamma^{bc}\dot\gamma_{ac},\\
 \Gamma^t_{ta}&=N^{-1}\partial_aN,&
 \Gamma^t_{tt}&=N^{-1}\partial_tN,&
 \Gamma^a_{tt}&=-N\gamma^{ab}\partial_b N.
 \end{aligned}
\]
The normal component of $\nabla_{\partial_a}(N^{-1}\partial_t)$
cancels, and its tangential component gives the stated $L$. For
example the two Hessian entries involving the normal are
\[
 \begin{aligned}
 \nabla^2f(\partial_a,\nu)
 &=\partial_a(N^{-1}\partial_t f)-L_a{}^b\partial_b f,\\
 \nabla^2f(\nu,\nu)
 &=N^{-2}\big(\partial_t^2 f-N^{-1}(\partial_tN)\partial_t f
                      +N\gamma^{ab}(\partial_a N)\partial_b f\big).
 \end{aligned}
\]
These identities convert arbitrary lapse data to the orthonormal
point frame of \eqref{quarticnormalboundary}. By
\eqref{quarticdeficit} only the first normal jet of an auxiliary
multiplier can matter in dimension six. A multiplier constant along
$t$ and one constant along $s$ with the same boundary value therefore
give the same boundary pairing, as their normal derivatives are both
zero. The order count in higher dimension need not have this property.

\subsection{A nonzero boundary example distinguishing the two cuts}
Work at the origin of the Euclidean half-space with inward coordinate
$s=x_6$. Choose the functions locally as
\begin{equation}\label{quarticexampleboundary}
 f_1=x_1s,\qquad f_2=f_3=f_4=x_1.
\end{equation}
Multiplication by cutoffs equal to one near the origin realizes the same
jets on a compact manifold with a flat collar patch. Write
\[
 q=|\xi|^2,\qquad z=\xi_6,\qquad
 p(\xi)=2\varepsilon(\xi)\iota(\xi)/q-I_{20},\qquad
 T=\partial_{\xi_1}p,\qquad T_z=\partial_zT .
\]
All lower homogeneous coefficients of $F$ vanish in Cartesian coordinates.
Since $df_1=s\,\dd x^1+x_1\,\dd s$, we have $a_1=0$ and
$\partial_s a_1=-iT$ at the origin. Both mixed second partial derivatives
of $f_1$ equal one, so the factor $1/2$ in \eqref{quarticabc} gives
$b_1=-T_z$. The other three leading symbols are $-iT$, independent of
the base point, and $b_2=b_3=b_4=0$.

For either cut $P$ and all its covariable derivatives vanish at the
origin. Thus cases I, III and V in \eqref{quarticBkernel} vanish.
For $1|234$ the remaining data are
\[
 P_s=-iT,\qquad P'=-T_z,\qquad Q=iT^3 .
\]
Cases II and IV give
\[
 \tr K_5=-\tfrac14\tr[T\partial_z^2(T^3)]
          -\tfrac12\tr[T_z\partial_z(T^3)] .
\]
Integration by parts in $z$ transfers the first derivative to $T$.
The boundary term vanishes since $T=O(|z|^{-1})$ and
$\partial_z(T^3)=O(|z|^{-4})$ at fixed $|\xi'|=1$. Hence
\begin{equation}\label{quarticflat13kernel}
 \mathsf C_6(\tr K_5)
 =-\tfrac14\mathsf C_6\bigl(\tr[T_z\partial_z(T^3)]\bigr).
\end{equation}
For $12|34$ the correction $J(a_1,a_2)$ vanishes because $a_2$
is independent of the base point. We obtain
\[
 P_s=-T^2,\qquad P'=iT_zT,\qquad Q=-T^2 .
\]
Case II is $-\tfrac14\tr[T^2\partial_z^2(T^2)]$, and case IV is
$-\tfrac12\tr[T_zT\partial_z(T^2)]$. Integration by parts gives
\begin{equation}\label{quarticflat22kernel}
 \mathsf C_6(\tr K_5)
 =\mathsf C_6\left\{\tfrac14\tr[(\partial_zT^2)^2]
                  -\tfrac12\tr[T_zT\partial_z(T^2)]\right\}=0.
\end{equation}
Indeed, put $D=T_zT$ and $E=TT_z$. Then $\partial_z(T^2)=D+E$.
Four times the integrand in braces is
$\tr(E^2-D^2+ED-DE)$, which vanishes since
$\tr(E^2)=\tr(D^2)$ and $\tr(ED)=\tr(DE)$.

\paragraph{Reduction of the fiber trace.}
Identify vectors and covectors by the Euclidean metric. Rotate the four
tangential axes orthogonal to $e_1$ so that
$\xi=(x,y,0,0,0,z)$, where $x=\xi_1$ and
$y^2=\xi_2^2+\cdots+\xi_5^2$. We take derivatives in the fixed
$e_1,e_6$ directions. Set $V=\operatorname{span}(e_1,e_2,e_6)$,
$W=V^\perp$, $n=\xi/\sqrt q$ and $M=2nn^{\mathsf T}-I_3$ on $V$.
In the splitting
\[
 \Lambda^3(V\oplus W)=
 \bigoplus_{j=0}^3\Lambda^j V\otimes\Lambda^{3-j}W
\]
the endomorphism $\varepsilon(n)\iota(n)$ projects onto forms containing
$n$ in an orthonormal basis beginning with $n$. Thus $p$ is constant on
the summands $j=0,3$. For $j=1$ it is $M$ on the first tensor factor.
The three-dimensional Hodge star identifies the action for $j=2$
with $-M$, since it interchanges the forms containing $n$ and those
orthogonal to this subspace. Each of $j=1,2$ occurs with multiplicity
three. Consequently any product of an even number of positive-order
derivatives of $p$ in these directions has trace equal to six times the
corresponding trace on $V$ with $p$ replaced by $M$.

For a unit vector $e$ set $a=e-(e\cdot n)n$ and
$S(a)=na^{\mathsf T}+an^{\mathsf T}$. Differentiating $n$ along $e$
gives $a/\sqrt q$, so $\partial_{\xi_e}M=2S(a)/\sqrt q$.
As $a\perp n$,
\[
 S(a)^2=|a|^2nn^{\mathsf T}+aa^{\mathsf T},\qquad
 S(a)^3=|a|^2 S(a).
\]
Taking $e=e_1$ and putting $B=(q-x^2)/q^2$ gives on the full bundle
\[
 T^3=4BT,\qquad \tr(T^2)=48B,\qquad \tr(T_zT)=24B_z.
\]
For the mixed derivative, write $R=I_3-2nn^{\mathsf T}$ and
$E_{16}=e_1e_6^{\mathsf T}+e_6e_1^{\mathsf T}$. In $V$ the indices
$1,6$ refer to the original coordinate directions. Differentiating
$nn^{\mathsf T}=\xi\xi^{\mathsf T}/q$ twice gives
\[
 q\,\partial_{\xi_1}\partial_z(nn^{\mathsf T})
 =E_{16}-2nn^{\mathsf T}E_{16}-2E_{16}nn^{\mathsf T}
    +4nn^{\mathsf T}E_{16}nn^{\mathsf T}=RE_{16}R .
\]
Since $R^2=I_3$ and $\tr_V E_{16}^2=2$, the reduction yields
$\tr(T_z^2)=6(4/q^2)\tr_V E_{16}^2=48/q^2$. We conclude that
\[
 \begin{aligned}
 -\tfrac14\tr[T_z\partial_z(T^3)]
  &=-B_z\tr(T_zT)-B\tr(T_z^2)
    =-24B_z^2-48B/q^2\\
  &=-48\,\frac{(q-x^2)q^2+2z^2(2x^2-q)^2}{q^6},
 \end{aligned}
\]
where $B_z=2z(2x^2-q)/q^3$. Expanding the numerator gives
\begin{equation}\label{quarticflatR}
 \begin{aligned}
 -\tfrac14\tr[T_z\partial_z(T^3)]
 &=-\frac{48}{(x^2+y^2+z^2)^6}\bigl(
 x^4y^2+3x^4z^2+2x^2y^4-2x^2z^4\\
 &\hspace{42mm}{}+y^6+5y^4z^2+7y^2z^4+3z^6\bigr).
 \end{aligned}
\end{equation}

\paragraph{Evaluation of the angular and normal moments.}
On $S^4$ write $\xi'=(x,\sqrt{1-x^2}\,\theta)$, with $\theta\in S^3$.
The surface measure is $(1-x^2)\,\dd x\,\dd S_\theta$. Integrating
first over $S^3$ and then substituting $t=x^2$ gives
\begin{equation}
 \int_{S^4}x^{2a}(1-x^2)^b\,\dd S
 =2\pi^2\int_0^1t^{a-1/2}(1-t)^{b+1}\,\dd t
 =\frac{2\pi^2\Gamma(a+\tfrac12)\Gamma(b+2)}
 {\Gamma(a+b+\tfrac52)}.
\end{equation}
In particular $y$ accounts for four coordinates. To use the factored
trace, set $X=x^2/q$ and $Z=z^2/q$. For nonnegative integers $a,b$
define $m_{ab}=\pi^{-3}\mathsf C_6(q^{-3}X^aZ^b)$.
The preceding angular formula with exponent zero on $1-x^2$ and the
normal beta integral of \eqref{quarticC} yield
\[
 \begin{aligned}
 m_{ab}
 &=\frac{1}{\pi^3}
   \frac{2\pi^2\Gamma(a+\tfrac12)}{\Gamma(a+\tfrac52)}
   \frac{\Gamma(b+\tfrac12)\Gamma(a+\tfrac52)}
        {\Gamma(a+b+3)}
 =\frac{(1/2)_a(1/2)_b}{(3)_{a+b}} ,
 \end{aligned}
\]
where $(u)_j=\Gamma(u+j)/\Gamma(u)$. Here
$m_{00}=1$, $m_{10}=m_{01}=1/6$, $m_{11}=1/48$ and
$m_{21}=m_{12}=1/160$. The factored integrand is
$-48q^{-3}(1-X+2Z-8XZ+8X^2Z)$. Its normalized integral is
\[
 -48(m_{00}-m_{10}+2m_{01}-8m_{11}+8m_{21})
 =-48\left(1-\frac16+\frac13-\frac16+\frac1{20}\right)
 =-\frac{252}{5}.
\]
Together with \eqref{quarticflat22kernel}, this proves
\begin{equation}\label{quarticnonzero}
 \boxed{\left.\Theta_5^{1|234}\right|_0
   =-\frac{252}{5}\pi^3\rho_6\,\dd V_\Sigma,
 \qquad \left.\Theta_5^{12|34}\right|_0=0.}
\end{equation}
In the interior formula every composition derivative in a base variable
lands on a later factor, all of which are constant in the base variables
here. Moreover $c_1=0$ and no two $b_j$ are nonzero. Hence $K_6|_0=0$.
The two boundary densities therefore differ even where their common
interior density vanishes.

\paragraph{A second boundary configuration.}
Keep the same geometry and take
\begin{equation}
 f_1=x_1s,\qquad f_2=s,\qquad f_3=x_1,\qquad f_4=s.
\end{equation}
Write $U=\partial_zp$. For $12|34$ one has
$P_s=-TU$, $P'=iT_zU$ and $Q=-TU$. Only cases II and IV survive,
for the same reason as in the first example. After integration by parts
in case II the trace to be integrated is
\[
 \begin{aligned}
 &\tfrac14\tr[(\partial_z(TU))^2]
       -\tfrac12\tr[T_zU\partial_z(TU)]\\
 &\hspace{10mm}=\tfrac14\tr[TU_zTU_z-T_zUT_zU].
 \end{aligned}
\]
Indeed $\partial_z(TU)=T_zU+TU_z$ and the two mixed products have
equal trace. For $1|234$ the data are $P_s=-iT$, $P'=-T_z$,
$Q=iUTU$. The same integrations as in \eqref{quarticflat13kernel}
give the trace
\[
 -\tfrac14\tr[T_z\partial_z(UTU)]
 =-\tfrac14\tr[T_zUT_zU+2T_zU_zTU].
\]
For the latter equality use transposition and cyclicity on the two
terms in which a derivative falls on $U$. The matrices are real symmetric
in the Euclidean orthonormal frame.

To evaluate both traces use the preceding reduction to $V$ and put
\[
 \alpha=x/\sqrt q,\quad \beta=z/\sqrt q,\quad
 a=e_1-\alpha n,\quad b=e_6-\beta n,\quad
 B_0=|b|^2=1-\beta^2,\quad C=a\cdot b=-\alpha\beta .
\]
In the decomposition $V=\mathbb R n\oplus n^\perp$ one has
$S(a)=\left(\begin{smallmatrix}0&a^{\mathsf T}\\a&0\end{smallmatrix}\right)$.
Differentiating in the fixed Euclidean frame gives
$\partial_z n=b/\sqrt q$, $\partial_z\alpha=C/\sqrt q$ and
$\partial_z a=-(Cn+\alpha b)/\sqrt q$. Thus the matrices corresponding
to $T,U,T_z,U_z$ on $V$ are respectively
\[
 \frac{2}{\sqrt q}S(a),\qquad
 \frac{2}{\sqrt q}S(b),\qquad
 \frac{2}{q}D,\qquad \frac{2}{q}E ,
\]
where
\[
 D=\begin{pmatrix}
 -2C&-(\beta a+\alpha b)^{\mathsf T}\\
 -(\beta a+\alpha b)&ab^{\mathsf T}+ba^{\mathsf T}
 \end{pmatrix},\qquad
 E=\begin{pmatrix}
 -2B_0&-2\beta b^{\mathsf T}\\
 -2\beta b&2bb^{\mathsf T}
 \end{pmatrix}.
\]
Here the splitting is imposed after differentiation. For a symmetric
block matrix $H=\left(\begin{smallmatrix}h&l^{\mathsf T}\\l&K\end{smallmatrix}\right)$,
multiplication gives
\[
 \tr_V[(S(w)H)^2]=2(w\cdot l)^2+2h\,w^{\mathsf T}Kw,
 \qquad
 S(a)S(b)=\begin{pmatrix}C&0\\0&ab^{\mathsf T}\end{pmatrix}.
\]
Put $J_0=\beta C+\alpha B_0=\alpha(1-2\beta^2)$. The first
identity evaluates the two squared products. For the mixed product
the second identity gives $C(DE)_{00}+b^{\mathsf T}(DE)_{\perp\perp}a$.
The two summands are each $4B_0C^2+2\beta C J_0$. Consequently
\[
 \begin{aligned}
 d_1&=\tr_V[(S(a)E)^2]=8(\beta^2-B_0)C^2,\\
 d_2&=\tr_V[(DS(b))^2]=2J_0^2-8B_0C^2,\\
 d_3&=\tr_V[DE S(a)S(b)]=8B_0 C^2+4\beta C J_0 .
 \end{aligned}
\]
The common factor in the two traces, including the absolute value
of the prefactor $1/4$, is $6\cdot 2^4/(4q^3)=24/q^3$.
Substituting $X=\alpha^2$, $Z=\beta^2$ gives
\[
 \begin{aligned}
 \frac{24}{q^3}(d_1-d_2)
   &=-48q^{-3}X(1-4Z),\\
 -\frac{24}{q^3}(d_2+2d_3)
   &=-48q^{-3}X(1-4Z+8Z^2).
 \end{aligned}
\]
For the second cut the normalized integral is
$-48(m_{10}-4m_{11})=-48(1/6-4/48)=-4$. This proves
\begin{align}
 \mathsf C_6(\tr K_5)
 &=\tfrac14\mathsf C_6\tr\bigl[TU_zTU_z-T_zUT_zU\bigr]\notag\\
 &=\mathsf C_6\left(-\frac{48x^2(x^2+y^2-3z^2)}{(x^2+y^2+z^2)^5}\right)
 =-4\pi^3.\label{quarticsecondnonzero}
\end{align}
For the first cut the extra monomial contributes $-48\cdot8m_{12}$,
so the normalized integral is $-4-384/160=-32/5$. Thus the same
normal-dependent data give two nonzero, different densities,
\[
 \boxed{\left.\Theta_5^{1|234}\right|_0
       =-\frac{32}{5}\pi^3\rho_6\,\dd V_\Sigma,\qquad
        \left.\Theta_5^{12|34}\right|_0
       =-4\pi^3\rho_6\,\dd V_\Sigma.}
\]

\subsection{A nonzero interior check}
In Euclidean six-space choose, near the origin,
\begin{equation}
 f_1=x_1^3/6,\qquad f_2=f_3=f_4=x_1.
\end{equation}
The first and second derivatives of $f_1$ vanish there, so
$a_1=b_1=0$ together with all their covariable derivatives.
The operator $\mathcal E$ differentiates only later factors in base
variables. Thus no composition term can differentiate the first factor
in a base variable. In $Z_2$ only $c_1a_2a_3a_4$ remains.
As $c_1=(i/6)p_{\xi_1\xi_1\xi_1}$ and $(-i)^3=i$, we obtain
\begin{equation}
 \tr K_6=-\tfrac16\tr[p_{\xi_1\xi_1\xi_1}(p_{\xi_1})^3].
\end{equation}

To evaluate this trace, take two independent nonzero covectors $\xi,\eta$.
The two-point formula on $\Lambda^3\mathbb R^6$ is
\[
 \tr[p(\xi)p(\eta)]
 =24\frac{(\xi\cdot\eta)^2}{|\xi|^2|\eta|^2}-4 .
\]
Indeed, normalize the covectors to unit length and fix the first as
$e_1$. The trace is quadratic in the second unit covector and invariant
under rotations fixing $e_1$, hence affine in the squared inner product.
At parallel arguments the trace is $20$ by $p^2=I$. At orthogonal
arguments the two projections $\varepsilon(e_j)\iota(e_j)$,
$j=1,2$, have rank ten and their product has rank $\binom41=4$.
Expanding the product of the two symbols gives $4\cdot4-2\cdot10
-2\cdot10+20=-4$. These values fix both coefficients.

Write $x=\xi_1$, $y^2=\sum_{\mu=2}^6\xi_\mu^2$ and $q=x^2+y^2$.
Differentiate the two-point formula in the second argument along $e_1$
before substituting the arguments $\xi+t e_1$ and $\xi$. This gives
\[
 \begin{aligned}
 \tr[p(\xi+t e_1)T(\xi)]
 &=\frac{48(q+tx)\bigl((x+t)q-(q+tx)x\bigr)}
         {(q+2tx+t^2)q^2}\\
 &=\frac{48ty^2}{q^2}
   \left[1-\frac{x}{q}t+
          \left(\frac{2x^2}{q^2}-\frac1q\right)t^2+O(t^3)\right].
 \end{aligned}
\]
The cubic Taylor coefficient on the left is
$\tr[p_{\xi_1\xi_1\xi_1}T]/6$. Multiplying it by $-4y^2/q^2$,
using $T^3=4y^2T/q^2$, yields
\begin{equation}\label{quarticflatbulk}
 \tr K_6=-\frac{192y^4(x^2-y^2)}{(x^2+y^2)^6}.
\end{equation}
On $S^5$ put $X=x^2$, so $y^2=1-X$.
The normalized moments of $X^a$ are $m_{a0}$ by
\eqref{quarticcylinderidentity}. In particular $m_{30}=
(1/2)(3/2)(5/2)/(3\cdot4\cdot5)=1/32$. The mean of the trace is
\[
 192\bigl(1-4m_{10}+5m_{20}-2m_{30}\bigr)
 =192\left(1-\frac46+\frac5{16}-\frac2{32}\right)=112.
\]
Restoring the volume of $S^5$ and the residue normalization proves
\begin{equation}\label{quarticbulknonzero}
 \boxed{\left.\Theta_6\right|_0=112\pi^3\rho_6\,\dd V_g.}
\end{equation}
In particular the grading argument for an odd product of commutators
cannot give a vanishing theorem for the quartic interior term.

\subsection{Sphere moments and independent geometric contractions}
We can also evaluate all three configurations directly on $S^5$.
This provides a joint check of the normal integration and the powers
of $q$ in the two boundary calculations. Set
\[
 \langle h\rangle=\pi^{-3}\int_{S^5}h\,\dd S,\qquad
 X=\xi_1^2,\qquad Z=\xi_6^2 .
\]
The moments needed in the preceding traces are
\begin{equation}
 \langle X\rangle=\langle Z\rangle=\frac16,\quad
 \langle X^2\rangle=\frac1{16},\quad
 \langle X^3\rangle=\frac1{32},\quad
 \langle XZ\rangle=\frac1{48},\quad
 \langle X^2Z\rangle=\langle XZ^2\rangle=\frac1{160}.
\end{equation}
In fact, dividing \eqref{quarticS} by its value at the constant
monomial gives a product of gamma ratios. Using
$\Gamma(t+1)=t\Gamma(t)$ gives the Dirichlet moment formula
\begin{equation}
 \left\langle\prod_{j=1}^6\xi_j^{2a_j}\right\rangle
 =\frac{\prod_{j=1}^6(1/2)_{a_j}}{(3)_{\sum_j a_j}},
 \qquad (u)_r=u(u+1)\cdots(u+r-1).
\end{equation}
For example, $\langle XZ\rangle=(1/2)^2/(3\cdot4)$, whereas
$\langle X^2Z\rangle=(1/2)^2(3/2)/(3\cdot4\cdot5)$.
The interior integrand in \eqref{quarticflatbulk} restricts to
\[
 -192(1-X)^2(2X-1)=192-768X+960X^2-384X^3.
\]
The mean is therefore
\begin{equation}
 192-\frac{768}{6}+\frac{960}{16}-\frac{384}{32}=112.
\end{equation}
For the first boundary configuration the substitution $y^2=1-X-Z$
in \eqref{quarticflatR} gives $-48(1-X+2Z-8XZ+8X^2Z)$.
Its mean is
\begin{equation}
 -48\left(1-\frac16+\frac{2}{6}-\frac8{48}+\frac8{160}\right)
 =-48\cdot\frac{21}{20}=-\frac{252}{5}.
\end{equation}
For the second configuration the two means in the order $1|234$,
$12|34$ are
\[
 -48\left(\frac16-\frac4{48}+\frac8{160}\right)=-\frac{32}{5},
 \qquad
 -48\left(\frac16-\frac4{48}\right)=-4 .
\]
They agree with the values obtained by integrating first in the normal
covariable.

These evaluations specify restrictions of the geometric expressions
to particular jets. The finite matrix formulas determine the general
coefficients, but the values on these examples alone do not separate
all possible contractions. For instance, let $H,K$ be symmetric Hessians
and $v,w$ the two remaining gradients. Pairing $v$ with $w$ leaves
two possible contractions of the Hessians. Pairing both vectors with
one Hessian leaves the trace of the other. Pairing one with each Hessian
leaves two possible orders. The resulting list is
\begin{gather}
 (\tr H)(\tr K)\langle v,w\rangle,\quad
 \langle H,K\rangle\langle v,w\rangle,\quad
 H(v,w)\tr K,\quad K(v,w)\tr H,\notag\\
 \langle Hv,Kw\rangle,\quad\langle Hw,Kv\rangle.
\end{gather}
Here the metric raises one index of each Hessian in the last line.
The curvature terms require separate scalar, Ricci and Riemann tensor
contractions. At the boundary the tangential, mixed and normal Hessian
components must be distinguished, as must $\tr L$ and the values of
$L$ on pairs of tangential gradients. The coefficients of all these
terms have yet to be tabulated individually. A tangential divergence
cannot be dropped from the local answer, since testing it against $f_0$
gives a pairing with $\overline\nabla f_0$, which is arbitrary at a point.

\subsection{Explicit geometric formulas on specified jet families}
Set $B_\lambda=\Theta_5^\lambda/\dd V_\gamma$ and
$I=\Theta_6/\dd V_g$. First suppose that the metric is flat near
the boundary point and the boundary is totally geodesic. Write
$H_1=\nabla^2f_1$, and let $v$ be a tangent vector. Prescribe
\[
 \begin{gathered}
 df_1=0,\qquad H_1=a(v^\flat\otimes\nu^\flat+\nu^\flat\otimes v^\flat),\\
 df_2=bv^\flat,\qquad df_3=cv^\flat,\qquad df_4=dv^\flat .
 \end{gathered}
\]
Every term of boundary weight five must use $H_1$ since $df_1=0$.
Only one derivative on each remaining function is then possible.
If $v\ne0$, a tangential orthogonal transformation sends $v/|v|$ to
$e_1$ and fixes $\nu$. Four-linearity multiplies the answer in
\eqref{quarticnonzero} by $abcd|v|^4$. Since
$H_1(\nu,\nabla^\Sigma f_2)=ab|v|^2$ and
$\langle\nabla^\Sigma f_3,\nabla^\Sigma f_4\rangle=cd|v|^2$, we obtain
\begin{equation}
 \boxed{\begin{aligned}
 B_{1|234}&=-\frac{252}{5}\pi^3\rho_6
 H_1(\nu,\nabla^\Sigma f_2)
 \langle\nabla^\Sigma f_3,\nabla^\Sigma f_4\rangle,\\
 B_{12|34}&=0 .
 \end{aligned}}
\end{equation}
For a second family retain $df_1=0$ and the same $H_1$, and set
\[
 df_2=b\nu^\flat,\qquad df_3=cv^\flat,\qquad df_4=d\nu^\flat .
\]
Now only $H_1$ and $df_3$ contribute a factor $|v|$ under the rotation.
Thus the common scaling factor for the two numerical values is
$abcd|v|^2=H_1(\nu,\nabla^\Sigma f_3)(\nu f_2)(\nu f_4)$.
The two traces evaluated in the second configuration give
\begin{equation}
 \boxed{\begin{aligned}
 B_{12|34}&=-4\pi^3\rho_6
 H_1(\nu,\nabla^\Sigma f_3)(\nu f_2)(\nu f_4),\\
 B_{1|234}&=-\tfrac{32}{5}\pi^3\rho_6
 H_1(\nu,\nabla^\Sigma f_3)(\nu f_2)(\nu f_4).
 \end{aligned}}
\end{equation}
Both families include $v=0$ by multilinearity.

At a flat interior point, let $v$ be any ambient tangent vector and
prescribe
\[
 \begin{gathered}
 df_1=0,\qquad\nabla^2f_1=0,\qquad
 \nabla^{(3)}f_1=a(v^\flat)^{\otimes3},\\
 df_2=bv^\flat,\qquad df_3=cv^\flat,\qquad df_4=dv^\flat .
 \end{gathered}
\]
The third derivative of $f_1$ accounts for three of the six derivatives.
The other three functions must each enter through their gradients.
For a nonzero $v$ an ambient rotation and four-linearity multiply
\eqref{quarticbulknonzero} by $abcd|v|^6$. This factor equals the
evaluation of $\nabla^{(3)}f_1$ on the three gradients, also for $v=0$.
Hence
\begin{equation}
 \boxed{I=112\pi^3\rho_6
 \nabla^{(3)}f_1(\nabla f_2,\nabla f_3,\nabla f_4).}
\end{equation}

Finally, consider a conformal image $\widehat g=e^{2\omega}g$ of any
of these configurations. The difference of the two Hessians is
\[
 \widehat\nabla^2 f_1-\nabla^2 f_1
 =-\dd\omega\otimes\dd f_1-\dd f_1\otimes\dd\omega
   +\langle\dd\omega,\dd f_1\rangle_g\,g .
\]
It vanishes at the specified points. In the interior family its covariant
derivative also vanishes there, since both $df_1$ and $\nabla^2 f_1$
vanish. Changing the connection on the Hessian contributes a term
linear in that Hessian, so $\widehat\nabla^{(3)}f_1=\nabla^{(3)}f_1$
at the point. Each gradient scales by $e^{-2\omega}$ and the unit normal
by $e^{-\omega}$. In the first boundary formula the mixed Hessian
evaluation thus contributes $e^{-3\omega}$ and the inner product
contributes $e^{-2\omega}$. In the second family the two normal
derivatives supply the same factor $e^{-2\omega}$. The interior
evaluation on three gradients contributes $e^{-6\omega}$. These are
exactly the scalar weights of the two densities. The identities therefore
extend to their conformal images, including a half-space rescaled to
have nonzero pure-trace second fundamental form. They do not determine
the unrestricted trace-free extrinsic or Weyl curvature coefficients.

\subsection{Flat formulas for arbitrary functions by generating polynomials}
We next derive formulas for arbitrary smooth functions in flat space
and on a flat product collar. As in the bilinear method of
\cite{Ugalde}, the coefficients can be recovered by testing on
exponentials. Here the location of the cut determines the shifts
in the symbol. Let $k_1,\ldots,k_4$ be independent covectors and put
$f_j(x)=e^{it k_j\cdot x}$. We work at nonzero covariables with
the flat multiplier
\[
 p(\xi)=2\varepsilon(\xi)\iota(\xi)/|\xi|^2-I_{20}.
\]
A change of the multiplier near zero frequency affects no homogeneous
symbol. Acting on a plane wave with constant fiber vector $w$ gives
\[
 [F,f_j](e^{i\xi\cdot x}w)=e^{i(\xi+tk_j)\cdot x}
                      [p(\xi+tk_j)-p(\xi)]w .
\]
In a block $J=(a,\ldots,b)$, all factors to the right of $j$ have
already acted when $A_j$ is applied. Its incoming frequency is
$\xi+t\sum_{h=j+1}^b k_h$. For example, a block of length two yields
\[
 [p(\xi+t(k_a+k_{a+1}))-p(\xi+tk_{a+1})]\,
 [p(\xi+tk_{a+1})-p(\xi)].
\]
Removing the common exponential
$e^{it(\sum_{j\in J}k_j)\cdot x}$ from the left symbol gives
\begin{equation}\label{flatblockgenerator}
 G_J(t,\xi)=\prod_{j=a}^b\left[
 p\left(\xi+t\sum_{h=j}^b k_h\right)
 -p\left(\xi+t\sum_{h=j+1}^b k_h\right)\right].
\end{equation}
For $c>0$ homogeneity implies $G_J(t,c\xi)=G_J(t/c,\xi)$.
Consequently $[t^r]G_J$ has degree $-r$ in $\xi$ and degree $r$
in the covectors $k_j$. Each difference in the product has zero
constant term, so the first possible degree in $t$ is the length of
the block. In the interior all four commutators form one block. Its
coefficient of order $-6$ gives
\begin{equation}\label{flatinteriorgenerator}
 \mathcal P_6(k_1,k_2,k_3,k_4)
 =\rho_6\mathsf S_6\left(\tr[t^6]G_{(1,2,3,4)}(t,\xi)\right).
\end{equation}
A constant-coefficient multilinear differential expression is
determined by its values on these independent exponentials. In
fact, a monomial $\prod_j k_j^{\alpha_j}$ corresponds to
$\prod_j(-i\partial_{x_j})^{\alpha_j}$ on independent copies of the
input variables. Distinct monomials have independent coefficients.
Equating polynomials and then restricting to the diagonal proves
the identity for arbitrary smooth jets,
\begin{equation}\label{flatallfunctions}
 \boxed{\Theta_6^{\rm flat}
 =\left.\mathcal P_6(-i\partial_{x_1},\ldots,-i\partial_{x_4})
 \prod_{j=1}^4f_j(x_j)\right|_{x_1=\cdots=x_4=x}\dd V.}
\end{equation}
Each $x_j$ is a full six-dimensional variable. The argument is
local, so cutoff functions identically one near the point give
the same identity on a flat coordinate patch.

For the boundary take $(J,K)=((1),(2,3,4))$ or $((1,2),(3,4))$.
Write $P=G_J$, $Q=G_K$, $u=\sum_{j\in J}k_j$,
$v=\sum_{j\in K}k_j$ and $z=\xi_6$. Compute the two block symbols
independently. In particular the frequency shifts for $P$ only
involve covectors from $J$. If the lengths are $d,e$ with $d+e=4$,
write $P=t^dP_0+t^{d+1}P_1+\cdots$ and similarly for $Q$. Then
\[
 [t^5](P\partial_z Q)=P_1\partial_z Q_0+P_0\partial_z Q_1.
\]
These are cases IV and V. Before the common phase is removed,
the tangential base derivative of the right block contributes
$itv_a$, and the normal derivatives of the two blocks contribute
$itu_6$ and $itv_6$, respectively. Each of cases I--III therefore
uses only $P_0,Q_0$ and one further power of $t$. Substitution in
\eqref{quarticBkernel} gives the degree-five polynomial
\begin{align}\label{flatboundarygenerator}
 \mathcal B_{J|K}(\mathbf k)=\rho_6\mathsf C_6\tr[t^5]\Big[
 &-\frac{i}{2}P\partial_zQ
 -\frac{it}{2}\sum_{a=1}^5v_a(\partial_{\xi_a}P)(\partial_zQ)\notag\\
 &-\frac{it}{4}u_6P\partial_z^2Q
 -\frac{it}{4}v_6(\partial_zP)(\partial_zQ)\Big].
\end{align}
The coefficient identification used for the interior now gives
the two boundary expressions
\begin{equation}
 \boxed{\Theta_5^{J|K,\rm flat}
 =\left.\mathcal B_{J|K}(-i\partial_{x_1},\ldots,-i\partial_{x_4})
 \prod_{j=1}^4f_j(x_j)\right|_{x_1=\cdots=x_4=x\in\Sigma}\dd V_\Sigma.}
\end{equation}
The moment rules \eqref{quarticS} and \eqref{quarticC} evaluate all
polynomial coefficients. For curved metrics, differentiating a moving
orthonormal frame would also differentiate its coefficients. The
coordinate symbols \eqref{quarticmetricmat}--\eqref{quarticabc}
retain those contributions through the connection and the inverse
recursion. They supply the curvature and second fundamental form
terms absent from the constant-coefficient generators.

\subsection{Third derivatives and collinear gradients for curved metrics}
The following result removes the rank-one restriction on the third derivative in the preceding interior test. It does not require a flat ambient metric.
\begin{proposition}
At an interior point suppose $df_1=0$, $\nabla^2f_1=0$, and
$\nabla f_2=bv$, $\nabla f_3=cv$, $\nabla f_4=dv$, where $v$ is arbitrary. Set $T=\nabla^{(3)}f_1$. Then
\begin{equation}\label{thirdsectorresult}
 \boxed{\Theta_6=\frac{56}{5}\pi^3\rho_6 bcd
 \left[T(v,v,v)+9|v|^2(\operatorname{tr}_gT)(v)\right]\dd V_g.}
\end{equation}
The derivatives of order two and higher of $f_2,f_3,f_4$ are unrestricted.
\end{proposition}
\begin{proof}
In normal coordinates the hypotheses imply that the first two
symbols $a_1,b_1$ and all their covariable derivatives vanish at the
point. No term of $\mathcal E$ differentiates the first factor in a
base variable, since each pair has its source strictly to the left of
its target. Hence all of $\mathcal E Z_1$ and $\mathcal E^2Z_0$ vanish,
even though derivatives of $b_1$ in base variables need not vanish.
In $Z_2$ only $c_1a_2a_3a_4$ remains. The terms in $c_1$ with $k$
and $h$ multiply first and second derivatives of $f_1$, respectively.
Thus even on a curved manifold,
\[
 c_1=\tfrac{i}{6}T_{ijk}p_{\xi_i\xi_j\xi_k},\qquad
 a_2a_3a_4=i bcd\,(\partial_{\xi_v}p)^3,
 \qquad \partial_{\xi_v}=\sum_i v^i\partial_{\xi_i}.
\]
Multiplying the two factors gives
\begin{equation}
 \frac{\Theta_6}{\dd V_g}=-\frac{\rho_6bcd}{6}
 \int_{S^5}\tr\left[T_{ijk}p_{\xi_i\xi_j\xi_k}
 (\partial_{\xi_v}p)^3\right]\dd S.
\end{equation}
At this point the connection terms in the third derivative of
$f_1$ contain $df_1$ or $\nabla^2 f_1$ and vanish. The tensor $T$
is therefore symmetric. For a unit $v=e_1$, invariance under the
orthogonal group fixing $e_1$ allows only $T_{111}$ and
$\sum_{a=2}^6 T_{1aa}$. Indeed, reflection in each transverse axis
requires that index to occur an even number of times, and permutations
of the transverse axes give equal coefficients. Restoring homogeneity
of degree three in $v$, the expression must have the form
\[
 \pi^3\rho_6bcd\left[A T(v,v,v)+B|v|^2(\operatorname{tr}T)(v)\right].
\]
The case $v=0$ is included by multilinearity. No restriction on
higher derivatives of $f_2,f_3,f_4$ was used in this reduction.
For $v=e_1$ the jet $f_1=x_1^3/6$ gives $A+B=112$ by
\eqref{quarticbulknonzero}. A second jet $f_1=x_1x_2^2/2$ has
$T_{122}=T_{212}=T_{221}=1$, with all other components zero. Thus
$T(v,v,v)=0$ and $(\tr_g T)(v)=1$. Its three equal contributions
replace the factor $-1/6$ by $-1/2$, so $B$ is the spherical mean of
\[
 -\tfrac12\tr[p_{\xi_1\xi_2\xi_2}(p_{\xi_1})^3].
\]
We compute this derivative using the two-point trace from the
interior example. Take $\theta\in S^5$, let $x=\theta_1$, $y=\theta_2$,
$X=x^2$, $Y=y^2$, and put $w=t e_1+r e_2$, $\ell=tx+ry$.
Write $p_1=\partial_{\xi_1}p(\theta)$. Differentiating
$24(\xi\cdot\eta)^2/(|\xi|^2|\eta|^2)-4$ in $\eta_1$ and then setting
$(\xi,\eta)=(\theta+w,\theta)$ gives
\[
 \tr[p(\theta+w)p_1]
   =48\,\frac{(1+\ell)(t-x\ell)}{1+2\ell+t^2+r^2}.
\]
Since $p_1^3=4(1-X)p_1$, the desired trace is the negative coefficient
of $tr^2$ in
\[
 192(1-X)(t-x\ell)\frac{1+\ell}{1+2\ell+t^2+r^2}.
\]
The Taylor coefficient carries the factor $1/(1!\,2!)$. The last
quotient expands as $1-\ell+2\ell^2-t^2-r^2+O(|w|^3)$. Only its
quadratic part contributes. Using $t-x\ell=(1-X)t-xy r$, we get
\[
 -\tfrac12\tr[p_{\xi_1\xi_2\xi_2}p_1^3]
 =192(1-X)\big[(1-X)(1-2Y)+4XY\big] .
\]
For a general covector write $x=\xi_1$, $y=\xi_2$ and
$z^2=\sum_{j=3}^6\xi_j^2$ locally in this computation. Substituting
$X=x^2/q$, $Y=y^2/q$ and multiplying by $q^{-3}$ to restore degree
$-6$ gives
\begin{equation}
 \frac{192(y^2+z^2)(5x^2y^2+x^2z^2-y^4+z^4)}{(x^2+y^2+z^2)^6}.
\end{equation}
To integrate the grouped variables, the Gaussian integral in the
last four directions is
$|S^3|\int_0^\infty e^{-z^2}z^{2c+3}\,\dd z=\pi^2\Gamma(c+2)$.
The first two directions contribute $\Gamma(a+1/2)\Gamma(b+1/2)$.
Dividing by the radial factor $\Gamma(a+b+c+3)/2$ in six dimensions
gives
\begin{equation}
 \int_{S^5}x^{2a}y^{2b}z^{2c}\dd S
 =\frac{2\pi^2\Gamma(a+1/2)\Gamma(b+1/2)\Gamma(c+2)}
 {\Gamma(a+b+c+3)}.
\end{equation}
In particular, the normalized moments for $x^2y^4,x^2y^2z^2,x^2z^4,y^6,y^4z^2,y^2z^4,z^6$ are respectively
\[
 \frac1{160},\quad\frac1{120},\quad\frac1{20},\quad
 \frac1{32},\quad\frac1{40},\quad\frac1{20},\quad\frac25.
\]
Expanding the numerator therefore yields
\[
 B=192\left(\frac5{160}+\frac6{120}+\frac1{20}
 -\frac1{32}-\frac1{40}+\frac1{20}+\frac25\right)
 =\frac{504}{5}.
\]
One may also condition on the first coordinate of $\theta$.
The other five squared coordinates have equal means for fixed $X$
and sum to $1-X$. Hence the conditional mean of $Y$ is $(1-X)/5$.
The polynomial above then gives
\[
 B=\tfrac{576}{5}\langle 1-3X^2+2X^3\rangle
   =\tfrac{576}{5}(1-3/16+2/32)=\tfrac{504}{5}.
\]
Thus $A=112-B=56/5$ and $B=9A$, proving \eqref{thirdsectorresult}
for every symmetric $T$ under the stated collinearity assumption.
\end{proof}

\subsection{Flat boundary vanishing for arbitrary tangential functions}
\begin{proposition}
Suppose the collar is locally a Euclidean half-space and $\partial_s f_j=0$ throughout that collar for $j=1,2,3,4$. Then, pointwise,
\begin{equation}
 \boxed{\Theta_5^{1|234}(f_1,f_2,f_3,f_4)
 =\Theta_5^{12|34}(f_1,f_2,f_3,f_4)=0.}
\end{equation}
There is no restriction on the tangential derivatives or on their mutual directions. This assertion uses the collar-constant multiplier convention of the conformal pairs.
\end{proposition}
\begin{proof}
Let $S$ fix the five tangential covectors and send $\dd s$ to
$-\dd s$. Its induced action $R=\Lambda^3 S$ is multiplication by
$-1$ on basis forms containing $\dd s$ and by $+1$ on the others.
On the full exterior algebra, conjugating exterior multiplication
and contraction by $\Lambda^*S$ replaces their argument by its
reflection. Since $|S\xi|^2=|\xi|^2$, on middle forms this gives
\[
 p(\xi',-z)=R p(\xi',z)R^{-1},\qquad R^2=I .
\]
All positive-order derivatives of the functions involving $s$ vanish
throughout the collar. Hence only tangential covariable derivatives of
$p$ occur in the commutator expansion. In composing such symbols any
term containing a right base derivative in $s$ is zero. Thus each of
$P,P',Q,Q'$ obeys the same reflection law. For any one of these
matrices $H$, the chain rule gives
\[
 (\partial_z^j H)(\xi',-z)=(-1)^j R(\partial_z^j H)(\xi',z)R^{-1}.
\]
The base derivatives in cases II and III vanish. In I, IV and V each
product $W$ contains precisely one $\partial_z$, so its full trace
satisfies
\[
 \tr W(\xi',-z)=-\tr(RW(\xi',z)R^{-1})=-\tr W(\xi',z).
\]
The integral over $z$ vanishes for fixed $\xi'$. Reflection of $z$
alone also exchanges the Hardy pole parts, so the projected trace
need not be odd. Lemma~\ref{lem:half} gives zero for the projected
integral after integration in both covariables. This proves the two
pointwise identities on the boundary. The earlier tests involving
$x_1s$ or $s$ fall outside the hypothesis, since their normal
derivatives need not vanish on a collar.
\end{proof}

\subsection{Full residues and the multiplier hypothesis}
For the collar-constant multiplier used in the construction, the final answer is
\begin{equation}\label{quarticfullanswer}
 \boxed{\mathcal Q_\lambda(f_0;\mathbf f)
 =\rho_6\int_M f_0\mathsf S_6(\tr K_6)\dd V_g
 +\rho_6\int_\Sigma f_0\mathsf C_6(\tr K_5^\lambda)\dd V_\gamma,}
\end{equation}
where $K_5^\lambda$ uses the chosen blocks in
\eqref{quarticblocks13}--\eqref{quarticBkernel}. To allow arbitrary
$f_0$, replace $P,P'$ by $f_0P,f_0P'$. There is no composition
correction within the block because $\partial_\xi f_0=0$. In case I
the tangential base derivative acts on $Q$. In III the left
derivative is a covariable derivative, and in IV and V there is no
left base derivative. Only case II can differentiate the multiplier,
and it contributes
\[
 -\tfrac14\partial_s(f_0P)\partial_z^2Q
   =-\tfrac14 f_0(\partial_s P)\partial_z^2Q
     -\tfrac14(\nu f_0)P\partial_z^2Q
       \quad\text{on }\Sigma.
\]
The order constraint excludes both higher normal derivatives and
mixed derivatives of $f_0$.

To see why the last term is necessary, take the flat half-space and
set $f_0=s$, $f_1=f_2=f_3=f_4=x_1$ near the origin. Then
$f_0|_\Sigma=0$ and $\nu f_0=1$. The leading symbols are all $-iT$
with $T=p_{\xi_1}$. Integrating by parts in $z$, the scalar
coefficient multiplying $\rho_6\nu f_0$ is
\[
 -\tfrac14\mathsf C_6\tr(P\partial_z^2 Q)
 =\tfrac14\mathsf C_6\tr\big((\partial_zP)(\partial_z Q)\big).
\]
For $1|234$ the right side is the negative of
\eqref{quarticflat13kernel}, hence $252\pi^3/5$. For $12|34$ it is
$\tfrac14\mathsf C_6\tr[(\partial_z T^2)^2]$. We evaluate the latter
using the three-dimensional reduction of Section~10.7.
Write $\xi=(x,y,z)$ in $V$, put $h=y^2+z^2$, $q=x^2+h$,
$B=h/q^2$, and assume $h>0$. The square of the reduced matrix
$T_V=\partial_{\xi_1}M$ equals $4B D$, where $D$ projects onto the
plane spanned by $e_1$ and $d=(0,y,z)/\sqrt h$. Indeed
$S(a)^2=|a|^2nn^{\mathsf T}+aa^{\mathsf T}$ and this plane equals
$\operatorname{span}(n,a)$. Since $D=e_1e_1^{\mathsf T}+dd^{\mathsf T}$,
\[
 \tr_V D^2=2,\qquad \tr_V(DD_z)=0,\qquad
 \tr_V(D_z^2)=2|d_z|^2=2y^2/h^2.
\]
The middle equality follows by differentiating the constant trace
of $D^2$. The last follows from $d\cdot d_z=0$ and
$d_z=(e_6-(z/\sqrt h)d)/\sqrt h$. The factor six from the two
nonconstant exterior degrees now gives
\[
 \begin{aligned}
 \tr[(\partial_z T^2)^2]
 &=6\cdot16\big(2B_z^2+2B^2y^2/h^2\big)\\
 &=192\big(B_z^2+y^2/q^4\big).
 \end{aligned}
\]
The last expression is smooth also at $h=0$ for $\xi\ne0$.
On $S^5$ it is $768Z(2X-1)^2+192(1-X-Z)$, where $X=x^2$,
$Z=z^2$. Applying \eqref{quarticcylinderidentity} yields
\[
 \frac{1}{4\pi^3}\mathsf C_6\tr[(\partial_z T^2)^2]
 =192\left(\frac4{160}-\frac4{48}+\frac16\right)
   +48\left(1-\frac26\right)=\frac{264}{5}.
\]
Thus even when the four inputs are tangential and the multiplier
vanishes on the boundary, its first normal derivative can be
detected by either cut. Combining the product rule above with the
interior term proves the unrestricted formula
\begin{align}\label{quarticarbitraryf0}
 \mathcal Q_\lambda(f_0;\mathbf f)
 ={}&\int_M f_0\Theta_6+\int_\Sigma f_0\Theta_5^\lambda\notag\\
 &-\frac{\rho_6}{4}\int_\Sigma(\nu f_0)
       \mathsf C_6\bigl(\tr[P\partial_z^2Q]\bigr)\dd V_\gamma.
\end{align}
Here $P,Q$ are precisely the leading block symbols for the chosen
cut. In dimension six the condition $\nu f_0|_\Sigma=0$ suffices
to recover \eqref{quarticfullanswer}. For arbitrary even $n$ the
fixed multiplier convention in Theorem~\ref{thm:quarticpairs}
removes all positive normal jets allowed by \eqref{quarticdeficit}.

\section{Verification and the limits of the conclusions}
The boundary order condition counts the operations available in each
calculation. For two commutators in dimension four there are five
cases. Equations~\eqref{cancel} and \eqref{rational} give the
coefficient $8\pi^2\rho_4$ in \eqref{main}. In particular the
extrinsic terms in \eqref{geometric} arise from differentiating the
normal data, with no additional independent $L^\circ$ term. The
weighted torus example in Section~6 detects the local density even
though its integral against a constant is zero. In all even dimensions
\eqref{divformula} accounts for the latter cancellation. An operator
obtained by solving a conformally covariant boundary problem uses
additional data, as the cylinder in Section~8 illustrates.

For three commutators in dimension four the two cuts have one boundary
case each. Grading eliminates its fiber trace and each of the six
interior contributions before integration. For four commutators in
dimension six the trace can be nonzero. The two cuts share
\eqref{quarticK6}, while \eqref{quarticblocks13} and
\eqref{quarticblocks22} lead to different boundary values already
in \eqref{quarticnonzero}. The unrestricted multiplier calculation
also separates the coefficient of $\nu f_0$ from that of $f_0|_\Sigma$.

The finite formulas determine the densities for general smooth
metric jets. The evaluated geometric families specify individual
contractions under their stated hypotheses. An expansion of every
coefficient into an independent list of curvature, Hessian and second
fundamental form contractions would require further tensor reduction.

\section*{Acknowledgements}
The author was supported by the Science and Technology Development Plan Project of Jilin Province, China (No.~20260102245JC), and NSFC (No.~11771070).

\section*{Data availability}
This manuscript has no associated data.

\section*{Declarations}
\noindent\textbf{Conflict of interest.} This manuscript has no conflict of interest.

\end{document}